\documentclass[11pt,a4paper]{article}
\usepackage[hmargin=26mm,top=28mm,bottom=29mm]{geometry}
\usepackage[T1]{fontenc}
\usepackage{amsmath,amssymb,amsthm}
\usepackage{mathpazo}
\usepackage{microtype}
\usepackage{graphicx}
\usepackage{booktabs}
\usepackage[font=small,labelfont=bf]{caption}
\usepackage{cite}
\usepackage[hidelinks,hypertexnames=false]{hyperref}
\hypersetup{
    pdftitle={A Fully Decoupled, Linearly Convergent Primal-Dual Hybrid Gradient Solver for the Cahn--Hilliard Equation with Flory--Huggins Potential},
    pdfauthor={Heyan Zhu, Hao Wu and Wenbin Chen}
}

\newtheorem{theorem}{Theorem}[section]
\newtheorem{lemma}{Lemma}[section]
\newtheorem{corollary}{Corollary}[section]
\theoremstyle{definition}
\newtheorem{remark}{Remark}[section]
\newtheorem{proposition}{Proposition}[section]
\newtheorem{assumption}{Assumption}[section]
\numberwithin{equation}{section}

\allowdisplaybreaks[4]
\newcommand{\dt}{{\Delta t}}
\newcommand{\na}{\nabla}

\title{\bfseries A Fully Decoupled, Linearly Convergent\\
       Primal-Dual Hybrid Gradient Solver for the\\
       Cahn--Hilliard Equation with Flory--Huggins Potential}
\author{Heyan Zhu$^{1}$ \qquad Hao Wu$^{2,*}$ \qquad Wenbin Chen$^{2}$\\[0.6em]
        \small $^{1}$School of Mathematical Sciences, Fudan University, Shanghai 200433, P.~R.~China\\[0.15em]
        \small $^{2}$School of Mathematical Sciences and Shanghai Key Laboratory for\\
        \small Contemporary Applied Mathematics, Fudan University, Shanghai 200433, P.~R.~China}
\date{}

\begin{document}

\maketitle
\begingroup
\renewcommand{\thefootnote}{\fnsymbol{footnote}}
\footnotetext[1]{Corresponding author: Hao Wu.}
\footnotetext[0]{\begin{tabular}{@{}lll@{}}
    Heyan Zhu & \href{mailto:hyzhu25@m.fudan.edu.cn}{\texttt{hyzhu25@m.fudan.edu.cn}} & ORCID: \href{https://orcid.org/0009-0005-1691-8697}{0009-0005-1691-8697}\\
    Hao Wu & \href{mailto:haowufd@fudan.edu.cn}{\texttt{haowufd@fudan.edu.cn}} & ORCID: \href{https://orcid.org/0000-0003-0342-4709}{0000-0003-0342-4709}\\
    Wenbin Chen & \href{mailto:wbchen@fudan.edu.cn}{\texttt{wbchen@fudan.edu.cn}} & ORCID: \href{https://orcid.org/0000-0001-8305-0764}{0000-0001-8305-0764}
\end{tabular}}
\endgroup

\begin{abstract}
Discretization of the Cahn--Hilliard equation with the Flory--Huggins potential by convex splitting leads to nonlinear systems with logarithmic singularities.
We derive a primal-dual hybrid gradient (PDHG) solver by taking the Legendre--Fenchel conjugate of the mixing entropy in the fixed-mass minimization problem.
Each iteration preserves mass and requires a constant-coefficient linear solve and a scalar nonlinear solve at each point.
For the first-order time discretization, we prove global convergence when $\tau \delta < 1$.
Under suitable regularity and uniform separation assumptions, initialization from the preceding time level gives a uniform bound on the dual iterates for sufficiently small time steps. This bound yields Q-linear contraction of the Lyapunov functional.
For the fully discrete first-order and stabilized BDF2 schemes, the contraction bound is independent of the mesh size when $\tau \delta < 1$, the exact grid solutions are uniformly separated, and the time step is sufficiently small.
We test the iteration under mesh refinement and compare it with ADMM and preconditioned steepest descent near the logarithmic singularities.
\end{abstract}

\begin{quote}
\small
\noindent\textbf{Keywords.} Cahn--Hilliard equation, Flory--Huggins potential, convex splitting, primal-dual hybrid gradient method, saddle-point optimization, global linear convergence, mesh-independence.

\smallskip
\noindent\textbf{Mathematics Subject Classification (2020).} 65M12, 65H10, 65K10, 35K55.
\end{quote}

\section{Introduction}
The Cahn--Hilliard equation \cite{cahn1958free} models phase separation in binary mixtures. Its diffuse interface formulation accommodates changes in the topology of the interface \cite{du2020phase, Garcke-book}. We consider the system
\begin{subequations} \label{eq:CH_continuous}
    \begin{align}
        \partial_t u & = \Delta w, \label{eq:CH_u}
        \\
        w &= -\epsilon^2 \Delta u + \ln(1+u) - \ln(1-u) - \theta_0 u,  \label{eq:CH_mu}
    \end{align}
\end{subequations}
in $\Omega \times (0,\infty)$. The spatial domain $\Omega \subset \mathbb{R}^d$ ($d=2,3$) is usually a bounded domain with a smooth or (convex) Lipschitz boundary. For simplicity, hereafter we take $\Omega = (0, L)^d$ for some fixed constant $L>0$, and supplement the equations \eqref{eq:CH_u}--\eqref{eq:CH_mu} with periodic boundary conditions for $(u,w)$. In addition, we impose the initial condition
\begin{align}
u|_{t=0}=u_0(x),\quad \text{in}\ \Omega.
\label{eq:CH_ini}
\end{align}
Here, the unknown function $u:\Omega \times \lbrack 0,\infty) \to [-1,1]$ is an order parameter (i.e., the phase-field variable) related to the local concentrations of the two components of a binary mixture, for example, the difference in volume fractions. By definition, $u$ takes its value in the physical interval $[-1,1]$, with $\pm 1$ corresponding to the pure states and the values in between for the mixture. In the diffuse interface framework, partial
miscibility is allowed within a thin transition layer of positive width and the free interface can be approximately captured by the zero level set of $u$. The scalar function $w:\Omega \times \lbrack 0,\infty) \to \mathbb{R}$ denotes the chemical potential, which is given by the variational derivative of the Ginzburg--Landau type free energy:
\begin{equation}
    E(u) = \int_{\Omega} \Big( \frac{\epsilon^2}{2} |\nabla u|^2 + \Psi(u)\Big) \mathrm{d}x.
    \notag
\end{equation}
The gradient term penalizes spatial variations in the composition, and $\epsilon > 0$ controls the thickness of the diffuse interface. We take the mixing potential $\Psi$ to be the Flory--Huggins potential \cite{cahn1958free, doi2013soft}
\begin{align}
\Psi_{\text{FH}}(u)= (1+u)\ln(1+u) + (1-u)\ln(1-u) - \frac{\theta_0}{2} u^2, \quad u\in [-1,1],
\label{FH}
\end{align}
in which we have normalized one coefficient related to the temperature to be one and denote the critical temperature of phase separation by $\theta_0$. When $\theta_0>2$, $\Psi_{\text{FH}}$ adopts a double-well structure with two minima in $(-1,1)$. The logarithmic potential $\Psi_{\text{FH}}$ can be derived from statistical mechanics. It is often referred to as a singular potential, as its derivatives become unbounded near the end points $\pm 1$.

Under periodic boundary conditions, integrating \eqref{eq:CH_u} over $\Omega$ gives mass conservation,
$$
\int_\Omega u(x,t)\,\mathrm{d}x = \int_\Omega u_0(x)\,\mathrm{d}x,
\quad \forall\, t\geq 0,
$$
where $u_0$ is given by the initial condition \eqref{eq:CH_ini}.
With unit mobility, \eqref{eq:CH_continuous} is the $H^{-1}$ gradient flow of $E$ at fixed mass (see \cite{Fife2000} for homogeneous Neumann conditions). Testing \eqref{eq:CH_u} with $w$ formally yields
\begin{align*}
\frac{\mathrm{d}}{\mathrm{d}t}E(u) + \int_\Omega |\nabla w|^2\,\mathrm{d}x=0,\quad \forall \, t>0.
\end{align*}

Numerical schemes for the Cahn--Hilliard equation include finite difference, finite element and spectral discretizations in space \cite{chen1998applications, elliott1992error, furihata2001stable}, as well as various time discretizations \cite{du2020phase, du2021maximum, hochbruck2010exponential, tang2018effective, tang2020efficient}. In the shallow quench regime, the logarithmic potential \eqref{FH} is often approximated by a fourth-order polynomial such as
\begin{equation}
\Psi_{\text{reg}}(u)=\frac{1}{4}(1-u^2)^2,\quad u\in\mathbb{R}. \notag
\end{equation}
For the polynomial potential, the Cahn--Hilliard equation has no maximum principle enforcing $|u| \leq 1$. The Flory--Huggins potential \eqref{FH} retains the logarithmic dependence of the free energy on the composition \cite{chen2019, cherfils2011cahn, elliott1996cahn}.
The Flory--Huggins potential itself is finite at $\pm 1$, whereas its derivative is singular at these two points.
For the strict separation property of the phase variable, we refer to \cite{abels2007convergence, cherfils2011cahn, debussche1995cahn, GP2025, li2021stability, miranville2004robust, Wu2022}.

For the implicit Euler finite element scheme, Copetti and Elliott \cite{copetti1992numerical} proved that the physical bounds are preserved under a restriction on the time step ensuring unique solvability.
For the first- and second-order finite difference schemes based on convex splitting, Chen et al. \cite{chen2019} established unconditional unique solvability.

In the nonlinear multigrid solver of Chen et al. \cite{chen2019}, the logarithm is extended linearly near the singularities.
Diegel et al. \cite{diegel2025convergence} proposed a preconditioned steepest descent (PSD) method with exact line search to minimize the discrete functional subject to the mass constraint. Under suitable regularity and separation assumptions and a linear refinement condition on the temporal and spatial step sizes, they proved the geometric convergence of the PSD iteration.

Recently, the alternating direction method of multipliers (ADMM) has also been applied to the convex splitting schemes for the Allen--Cahn and Cahn--Hilliard equations with logarithmic potentials \cite{jiang2026, li2025overcoming}.
In \cite{li2025overcoming}, Li, Liang and Qiao introduced two copies of $(u, w)$ and two Lagrange multipliers to enforce their equality.
At each iteration, one needs to solve a coupled linear system by the fast Fourier transform (FFT) and a nonlinear equation at each grid point.
The unconditional convergence of the ADMM iteration was established for both the first- and second-order schemes.
For structurally symmetric multicomponent Cahn--Hilliard systems, Li, Liang, Liu and Qiao (\href{https://arxiv.org/abs/2612.05404v1}{arXiv:2612.05404v1}) introduced separate concentration variables for the quadratic spatial terms and the entropy term.
In the two-component case, taking the concentrations to be $(1 \pm u)/2$ and the entropy coefficient to be one, we recover from (2.14)--(2.16) therein the functional associated with our fully discrete first-order scheme, up to a positive factor and an additive constant. For any given time step, the authors proved linear convergence of the ADMM iteration on a fixed grid, with a bound depending on the mesh size (see Theorem~4.12 and Remark~4.16 therein).
For the epitaxial thin film equation with slope selection and the phase-field crystal equation, Jiang and Lu (\href{https://arxiv.org/abs/2611.38635v1}{arXiv:2611.38635v1}, Theorem~4.1) derived mesh-independent bounds for the projected ADMM optimality residual.

On the other hand, Liu et al. \cite{LIU2024112753} developed a primal-dual hybrid gradient (PDHG) method for implicit schemes of reaction-diffusion equations (see also \cite{LIU2023111654} for conservation laws). In their treatment of the Cahn--Hilliard equation with a regular double-well potential, a Lagrange multiplier is introduced for the residual of the whole time-discrete system.
The derivative of the nonlinear term therefore enters the primal update.
For a quadratically regularized version of the iteration, Liu et al. \cite{liu2026analysis} obtained mesh-independent convergence rates for Lipschitz continuous reaction terms.
In our case, however, the derivative of the logarithmic term is given by $2/(1 - u^2)$, which becomes unbounded as $u$ approaches $\pm 1$.

In this work, we first eliminate the chemical potential $w$ and reformulate the time-discrete problem as a convex minimization problem subject to the mass constraint. To derive the PDHG iteration \cite{ChambolleAntonin2011AFPA, LIU2024112753}, we take the Legendre--Fenchel conjugate of the mixing entropy alone.
The operators $(-\Delta)^{-1}$ and $-\Delta$ remain in the quadratic part of the primal functional. The coupling is the $L^2$ inner product of $u$ and $\mu$.
At the saddle point, $\mu = \ln((1 + u)/(1 - u))$ is the logarithmic part of the chemical potential.

Both the two-component ADMM method of Li, Liang, Liu and Qiao and our PDHG method use FFTs on periodic grids and invert the scalar function $s \mapsto s + c \tanh(s/2)$, $c > 0$, at each grid point.
For the former, this follows by subtracting the two optimality conditions in (3.8) of their preprint and writing the difference of the two concentrations as $\tanh(s/2)$.
In our case, we first solve $\mu^{k+1} + \delta \tanh(\mu^{k+1}/2) = \mu^k + \delta u^k$ pointwise. We then use the extrapolation $2\mu^{k+1} - \mu^k$ to solve a scalar linear equation for $u^{k+1}$.
The mass constraint is satisfied at each iteration (cf. Proposition~\ref{thm:iter}).
For the ADMM iterate $u_2$, an estimate of the mass discrepancy in terms of the iteration residuals was derived in Proposition~4.5 and Remark~4.6 of \cite{li2025overcoming}.

For the convergence analysis, we first consider the first-order scheme in the time semi-discrete setting. We take $u^0 = u^{(n)} \in H^2_{\mathrm{per}}(\Omega)$ and $\mu^0 \in L^\infty_{\mathrm{per}}(\Omega)$ as the initial guess.
Under the condition $\tau \delta < 1$, we prove that the primal iterates converge strongly in $H^1(\Omega)$ and $L^\infty(\Omega)$, while the dual iterates converge weakly in $L^2(\Omega)$ (cf. Theorem~\ref{th:global_conv}).

The second derivative of the conjugate density, $\frac{1}{2} \mathrm{sech}^2(\mu/2)$, tends to zero as $|\mu| \to \infty$. The conjugate therefore lacks the uniform convexity used in the linear convergence analysis of Chambolle and Pock \cite{ChambolleAntonin2011AFPA}.
Under the hypotheses of Theorem~\ref{th:main_convergence}, initialization from the previous time level gives $V^0 \leq C_{\mathrm{init}} \Delta t$. An $H^2$ estimate and the Gagliardo--Nirenberg inequality give uniform separation of the primal iterates for sufficiently small $\Delta t$.
The dual equation then bounds $\{\mu^k\}$ in $L^\infty(\Omega)$, giving a positive lower bound for the second derivative of the conjugate density along the iterates. This yields an explicit Q-linear contraction factor for $V^k$ (see \cite{nocedal2006numerical} for the notions of Q- and R-linear convergence).
For the stabilized BDF2 scheme, the primal error equation has the same form with two different coefficients (cf. Remark~\ref{rem:bdf2}).
For both fully discrete schemes, we further assume that the separation constant is independent of $h$, $n$ and $\Delta t$.
Under the initialization and step size conditions in Corollary~\ref{cor:mesh}, both the contraction factor and the upper bound for $\Delta t$ are independent of $h$ and $n$.

The remainder of this paper is organized as follows. In Section~\ref{sec_2}, we derive the PDHG iteration for the convex splitting schemes.
Section~\ref{sec_3} is devoted to the convergence analysis in the time semi-discrete setting and its extension to the fully discrete schemes.
Finally, in Section~\ref{sec_4}, we present numerical experiments on phase coarsening and the performance of the proposed solver.

\section{The Proposed PDHG Framework}
\label{sec_2}
We derive the PDHG iteration for the first-order convex splitting scheme and then give its stabilized BDF2 counterpart.

\subsection{First-order temporal discretization}
Let $T>0$ be a given final time. For simplicity, we take the spatial domain as $\Omega = (0, L)^d \subset \mathbb{R}^d$ ($d \in \{2,3\}$), which is a hypercube of side length $L > 0$. Then we consider the Cahn--Hilliard equation \eqref{eq:CH_continuous} in $\Omega\times (0,T]$ subject to periodic boundary conditions for $(u,w)$ and the initial condition \eqref{eq:CH_ini}.

First, we introduce some notation. Let $X$ be a (real) Banach or Hilbert space with the associated norm denoted by $\|\cdot\|_X$. The symbol $X'$ stands for the dual space of $X$ and $\langle \cdot, \cdot\rangle_X$ denotes the duality product between $X'$ and $X$. The subscript $X$ will be omitted if there is no ambiguity. Next, we recall the Lebesgue and Sobolev spaces in the periodic setting (see, e.g., \cite{CWWY}). For $p \in [1, +\infty]$, we define
\begin{align*}
	L^p_{\text{per}}(\Omega)=\big\{f\in L^p_{\text{loc}}(\mathbb{R}^d)\,|\, f\ \text{is}\ \Omega\text{-periodic}\big\}\quad \text{and}\quad \mathring{L}^p_{\text{per}}(\Omega)=\Big\{f\in L^p_{\text{per}}(\Omega)\,\Big|\, \int_\Omega f\,\mathrm{d}x=0\Big\}.
\end{align*}
In addition, for $m\in \mathbb{Z}^+$ and $p\in [1,+\infty]$, we set
\begin{align*}
	W^{m,p}_{\text{per}}(\Omega)=\{f\in W^{m,p}_{\text{loc}}(\mathbb{R}^d)\,|\, f\ \text{is}\ \Omega\text{-periodic}\},\quad
	\mathring{W}^{m,p}_{\mathrm{per}}(\Omega)=W^{m,p}_{\text{per}}(\Omega)\cap \mathring{L}^p_{\text{per}}(\Omega).
\end{align*}
When $p=2$, we simply denote $W^{m,p}_{\text{per}}(\Omega)$, $\mathring{W}^{m,p}_{\text{per}}(\Omega)$ by $H^{m}_{\text{per}}(\Omega)$, $\mathring{H}^{m}_{\text{per}}(\Omega)$, respectively. For $m\in \mathbb{Z}^+$, we also define the spaces
$$
H^{-m}_{\text{per}}(\Omega)=(H^{m}_{\text{per}}(\Omega))' \quad\text{and}\quad \mathring{H}^{-m}_{\text{per}}(\Omega)=\big\{f\in H^{-m}_{\text{per}}(\Omega)\,|\, \langle f, 1\rangle_{H^{m}_{\text{per}}(\Omega)}=0\big\}.
$$
The standard scalar product in~$L^2_{\text{per}}(\Omega)$ will be denoted by  $\langle\cdot,\cdot\rangle_\Omega$. For simplicity, we use the notation $\|\cdot\|$, $\|\cdot\|_\infty$, $\|\cdot\|_{-1}$ for the norms in
$L^2_{\text{per}}(\Omega)$, $L^\infty_{\text{per}}(\Omega)$, $H^{-1}_{\text{per}}(\Omega)$, respectively.
The minus Laplacian $-\Delta: \mathring{H}^{1}_{\text{per}}(\Omega)\to \mathring{H}^{-1}_{\text{per}}(\Omega)$ is an isomorphism. Its inverse will be denoted by $(-\Delta)^{-1}$. For any $f\in \mathring{H}^{-1}_{\text{per}}(\Omega)$, we set $\|f\|_{-1}=\|\nabla (-\Delta)^{-1} f\|$, which is an equivalent norm on $\mathring{H}^{-1}_{\text{per}}(\Omega)$. In addition, we recall the Poincar\'{e}--Wirtinger inequality
\begin{align}
\|f\|\leq C_\mathrm{P}\|\nabla f\|,\qquad \forall\, f\in \mathring{H}^{1}_{\text{per}}(\Omega),
\label{PW}
\end{align}
where $C_\mathrm{P}$ is a positive constant that depends solely on $\Omega$.

To numerically integrate the Cahn--Hilliard equation \eqref{eq:CH_continuous}, we consider a uniform temporal partition $t_n = n \Delta t$ for $n = 0, 1, \dots, \lfloor T/\dt \rfloor$, where $\Delta t > 0$ is the temporal step size. For a given iterate $u^{(n)}$ at the time step $t_n$, the classic first-order convex-splitting temporal discretization for the Cahn--Hilliard equation \eqref{eq:CH_continuous} reads as follows (see \cite{chen2019} for the corresponding fully discrete scheme with spatial discretization):
\begin{align}
    \frac{u^{(n+1)} - u^{(n)}}{\Delta t} &= \Delta w^{(n+1)}, \label{eq:semi_scheme_u}\\
    w^{(n+1)} &= -\epsilon^2 \Delta u^{(n+1)} + \ln \left( \frac{1+u^{(n+1)}}{1-u^{(n+1)}} \right) - \theta_0 u^{(n)}. \label{eq:semi_scheme_w}
\end{align}

The unique solvability of the scheme \eqref{eq:semi_scheme_u}--\eqref{eq:semi_scheme_w} is guaranteed by the following proposition:
\begin{proposition}
\label{thm:separation}
Assume that
$u^{(n)} \in H^1_{\mathrm{per}}(\Omega)$ satisfies
$$\|u^{(n)}\|_\infty \leq 1\quad \text{and}\quad \mathrm{mean}(u^{(n)}) := \frac{1}{|\Omega|}\int_\Omega u^{(n)}\,\mathrm{d}x\in (-1,1).$$
Then the elliptic system \eqref{eq:semi_scheme_u}--\eqref{eq:semi_scheme_w} subject to periodic boundary conditions admits a unique strong solution $(u^{(n+1)}, w^{(n+1)}) \in H^2_{\mathrm{per}}(\Omega) \times H^2_{\mathrm{per}}(\Omega)$ that satisfies \eqref{eq:semi_scheme_u}--\eqref{eq:semi_scheme_w}
almost everywhere in $\Omega$, and the mass conservation property
\begin{align}
\label{semi-ms}
\mathrm{mean}(u^{(n+1)})=\mathrm{mean}(u^{(n)}).
\end{align}
In addition, there exists a small constant $\delta_1 \in (0, 1)$, depending on $\epsilon$, $u^{(n)}$, $\theta_0$, $\Omega$ and $\Delta t$, such that
\begin{equation}\label{semi-sp}
    \|u^{(n+1)}\|_{\infty} \le 1 - \delta_1.
\end{equation}
\end{proposition}

\begin{remark}
The Appendix gives the proof of Proposition~\ref{thm:separation}. Since $u^{(n)}$ and $u^{(n+1)}$ belong to $H^1_{\mathrm{per}}(\Omega)$, elliptic regularity in \eqref{eq:semi_scheme_u} also gives $w^{(n+1)} \in H^3_{\mathrm{per}}(\Omega)$. For the corresponding fully discrete scheme, unique solvability, mass conservation and strict separation on a fixed grid hold for any $\Delta t, h > 0$ (see \cite[Theorem 2.1]{chen2019}).
\end{remark}

\subsection{The primal-dual iteration scheme}

The semi-discrete scheme \eqref{eq:semi_scheme_u}--\eqref{eq:semi_scheme_w} can be equivalently formulated as the first-order optimality condition of a strictly convex minimization problem. Due to the mass conservation property \eqref{semi-ms}, we define the admissible space $\mathcal{A}$ as:
\begin{equation}
    \mathcal{A} := \left\{ u \in H_{\mathrm{per}}^1(\Omega) \;\middle|\; \int_\Omega u \, \mathrm{d}x = \int_\Omega u^{(n)} \, \mathrm{d}x \ \ \text{and}\ \  |u| < 1 \text{ a.e. in} \ \Omega \right\},
\end{equation}
where $u^{(n)}$ is a given datum as in Proposition~\ref{thm:separation}. Then the solution $u^{(n+1)}$ can be sought equivalently by minimizing the energy functional $\mathcal{E}(u) = \mathcal{H}(u) + \mathcal{F}(u)$ over $\mathcal{A}$, where
\begin{align}
    \mathcal{H}(u) &= \frac{1}{2\Delta t} \|u - u^{(n)}\|_{-1}^2 + \frac{\epsilon^2}{2} \|\nabla u\|^2 - \theta_0 \langle u, u^{(n)} \rangle_{\Omega},
    \notag \\
    \mathcal{F}(u) &= \int_{\Omega} \big( (1+u)\ln(1+u) + (1-u)\ln(1-u) \big)\, \mathrm{d}x.
    \notag
\end{align}
The quadratic functional $\mathcal{H}$ contains the spatial operators, while $\mathcal{F}$ is the convex mixing entropy.

We extend $\mathcal{F}$ to $L^2(\Omega)$ by using the convention $0\ln 0 = 0$ and assigning the value $+\infty$ when $|u| > 1$ on a set of positive measure.
The mass constraint is imposed on the primal variable.
For $\mu \in L^2(\Omega)$, the pointwise maximizer in the conjugate is $u = \tanh(\mu/2)$, which gives
\begin{equation}
    \mathcal{F}^*(\mu)
    = \sup_{u} \big\{ \langle u, \mu \rangle_{\Omega} - \mathcal{F}(u) \big\}
    = \int_{\Omega} 2 \ln \left( \cosh \left( \frac{\mu}{2} \right) \right) \mathrm{d}x.
    \notag
\end{equation}
By biconjugacy, the extended problem is equivalent to minimizing $\sup_{\mu \in L^2(\Omega)}\mathcal{L}(u, \mu)$ over all $u \in H^1_{\mathrm{per}}(\Omega)$ with the prescribed mean, where the Lagrangian is given by
\begin{equation}
\notag
    \mathcal{L}(u, \mu) = \mathcal{H}(u) + \langle u, \mu \rangle_{\Omega} - \mathcal{F}^*(\mu).
\end{equation}
By convexity, the strictly separated solution in Proposition~\ref{thm:separation} also minimizes the extended functional. Taking variations of $u$ in the zero-mean subspace and arbitrary variations of $\mu$, we obtain the Karush--Kuhn--Tucker (KKT) conditions
\begin{align}
    & \frac{1}{\Delta t} (-\Delta)^{-1}(\hat{u} - u^{(n)}) - \epsilon^2 \Delta \hat{u} - \theta_0 u^{(n)} + \hat{\mu} - \frac{1}{|\Omega|} \int_\Omega \left( - \theta_0 u^{(n)} + \hat{\mu} \right)\, \mathrm{d}x=0, \label{eq:kkt_u}
    \\
    & \hat{u} -\tanh\left(\frac{\hat{\mu}}{2}\right)=0. \label{eq:kkt_mu}
\end{align}
Here we have used the mass constraint $\mathrm{mean}(\hat{u}) = \mathrm{mean}(u^{(n)})$ in \eqref{eq:kkt_u}.

\begin{remark}
Equation \eqref{eq:kkt_mu} gives the logarithmic contribution to the chemical potential,
$$
\hat{\mu} = \ln\left(\frac{1+\hat{u}}{1-\hat{u}}\right).
$$
In \eqref{eq:kkt_u}, subtracting the mean projects $\hat{\mu} - \theta_0 u^{(n)}$ onto the zero-mean subspace.
Setting $w^{(n+1)} = -\epsilon^2 \Delta \hat{u} + \hat{\mu} - \theta_0 u^{(n)}$ gives \eqref{eq:semi_scheme_w}. Applying $-\Delta$ to \eqref{eq:kkt_u} then gives \eqref{eq:semi_scheme_u} for $u^{(n+1)} = \hat{u}$.
Conversely, applying $(-\Delta)^{-1}$ to \eqref{eq:semi_scheme_u} determines the zero-mean part of $w^{(n+1)}$ and yields \eqref{eq:kkt_u}.
\end{remark}

Starting from $(u^0, \mu^0)$, the PDHG iteration reads
\begin{align}
    \frac{\mu^{k+1} - \mu^k}{\delta} &= -\tanh\left(\frac{\mu^{k+1}}{2}\right) + u^k, \label{eq:cont_iter_dual} \\
    \bar{\mu}^{k+1} &= 2\mu^{k+1} - \mu^k,
    \label{mu-bar}\\
    \frac{u^{k+1} - u^k}{\tau} &= -(-\Delta)^{-1} \left( \frac{u^{k+1} - u^{(n)}}{\Delta t} \right) + \epsilon^2 \Delta u^{k+1} + \theta_0 u^{(n)} - \bar{\mu}^{k+1}  \notag \\
    &\qquad - \frac{1}{|\Omega|} \int_\Omega \left( \theta_0 u^{(n)} - \bar{\mu}^{k+1} \right) \mathrm{d}x, \label{eq:cont_iter_primal}
\end{align}
Here, $\tau, \delta > 0$ are the primal and dual step sizes, respectively. We assume that
\begin{align}
u^0 \in H^2_{\mathrm{per}}(\Omega),\quad \mu^0 \in L_{\mathrm{per}}^{\infty}(\Omega)\quad \text{with}\quad \|u^{0}\|_\infty \leq 1,\quad \mathrm{mean}(u^0) = \mathrm{mean}(u^{(n)}).
\label{ini-guess}
\end{align}
\begin{remark}
For $n \geq 1$, Proposition~\ref{thm:separation} ensures that \eqref{ini-guess} holds for
$$
u^0 = u^{(n)}\quad \text{and}\quad
\mu^0 = \mu^{(n)} := 2 \mathrm{arctanh}(u^{(n)})
= \ln \left( \frac{1+u^{(n)}}{1-u^{(n)}} \right).
$$
For $n = 0$, the same initialization satisfies \eqref{ini-guess} if $u^{(0)} \in H^2_{\mathrm{per}}(\Omega)$ and $\|u^{(0)}\|_\infty < 1$. When $\|u^{(0)}\|_\infty = 1$, boundedness of the logarithm may fail.
In that case, $\mu^0 = 0$ is admissible for Theorem~\ref{th:global_conv} provided $u^0 = u^{(0)}$ satisfies the primal conditions in \eqref{ini-guess}.
\end{remark}

\begin{proposition} \label{thm:iter}
Let the algorithmic step size $\tau>0$, $\delta>0$ be fixed.
Assume that the initial data $(u^0, \mu^0)$ satisfy \eqref{ini-guess}. Then for $n = 0, 1, \dots, \lfloor T/\dt \rfloor-1$, the semi-discrete iterative scheme
\eqref{eq:cont_iter_dual}--\eqref{eq:cont_iter_primal} is well-posed. More precisely, there exists a unique sequence $\{(u^k, \mu^k)\}$ that satisfies
$$
(u^k, \mu^k) \in H_{\mathrm{per}}^2(\Omega) \times L_{\mathrm{per}}^\infty(\Omega)\quad \text{with}\quad \mathrm{mean}(u^{k})=\mathrm{mean}(u^{(n)}),\quad \forall\,k \in \mathbb{Z}^+.
$$
\end{proposition}
\begin{proof}
For the given initial data $(u^0, \mu^0)$, in the dual update \eqref{eq:cont_iter_dual} with $k=0$, we find
$$
 \mu^{1} + \delta \tanh\left(\frac{\mu^{1}}{2}\right) =  \delta u^0 + \mu^0.
$$
Thanks to \eqref{ini-guess}, the right-hand side satisfies $ \delta u^0 +\mu^0 \in L_{\mathrm{per}}^\infty(\Omega)$. Because the scalar function $\Phi(s) = s + \delta \tanh(s/2)$ is a strictly monotonically increasing bijection on $\mathbb{R}$, its continuous inverse mapping uniquely determines $\mu^{1} \in L_{\mathrm{per}}^\infty(\Omega)$.

Next, we consider the primal update \eqref{eq:cont_iter_primal} with $k=0$. The task of finding $u^{1}$ that satisfies the constraint $\mathrm{mean}(u^{1})=\mathrm{mean}(u^{0})=\mathrm{mean}(u^{(n)})$ is equivalent to solving the following second-order linear elliptic equation
    \begin{align}
        & \left( \frac{1}{\tau} I - \epsilon^2 \Delta\right)  u^{1} + \frac{1}{\Delta t} (-\Delta)^{-1} (u^{1}-\mathrm{mean}(u^{1})) \notag \\
        &\qquad = \frac{1}{\tau} u^0  + \frac{1}{\Delta t} (-\Delta)^{-1} (u^{(n)}-\mathrm{mean}(u^{(n)}))
        + \theta_0 u^{(n)} - \bar{\mu}^{1} \notag\\
        &\qquad -\frac{1}{|\Omega|} \int_\Omega \left(  \theta_0 u^{(n)} -\bar{\mu}^{1}  \right) \mathrm{d}x \label{eq:primal_H2},
    \end{align}
    subject to periodic boundary conditions. Here, $I$ is the identity operator and  $\bar{\mu}^1= 2\mu^1-\mu^0 \in L_{\mathrm{per}}^\infty(\Omega)$ is already known (cf. \eqref{mu-bar} with $k=0$). We observe that the right-hand side of \eqref{eq:primal_H2} (at least) belongs to $L^2_{\mathrm{per}}(\Omega)$. Consequently, the Lax--Milgram theorem guarantees the existence of a unique weak solution $u^{1} \in H_{\mathrm{per}}^1(\Omega)$ to \eqref{eq:primal_H2} satisfying
    $\mathrm{mean}(u^{1})=\mathrm{mean}(u^{0})=\mathrm{mean}(u^{(n)})$. In addition, the standard theory for second-order elliptic equations further implies $u^{1} \in H_{\mathrm{per}}^2(\Omega)$. By the Sobolev embedding theorem $H_{\mathrm{per}}^2(\Omega) \hookrightarrow L^\infty_{\mathrm{per}}(\Omega)$ ($d\leq 3$), we also get $u^{1} \in L^\infty_{\mathrm{per}}(\Omega)$.

    The same argument applies at each step $k \geq 1$.
    Given $(u^k, \mu^k) \in H^2_{\mathrm{per}}(\Omega) \times L^\infty_{\mathrm{per}}(\Omega)$, it yields a unique pair $(u^{k+1}, \mu^{k+1})$ in the same space, with $\mathrm{mean}(u^{k+1}) = \mathrm{mean}(u^k) = \mathrm{mean}(u^{(n)})$. This proves Proposition~\ref{thm:iter} by induction.
\end{proof}

\subsection{Extension to higher-order temporal schemes}

We consider the stabilized BDF2 convex splitting scheme of \cite{chen2019},
\begin{align}
    \frac{3u^{(n+1)} - 4u^{(n)} + u^{(n-1)}}{2\Delta t} &= \Delta w^{(n+1)}, \label{eq:cont_bdf2_mu}\\
    w^{(n+1)} &= \ln \left( \frac{1+u^{(n+1)}}{1-u^{(n+1)}} \right) - \epsilon^2 \Delta u^{(n+1)} \notag\\*
    &\qquad - \theta_0(2u^{(n)} - u^{(n-1)}) - A \Delta t \theta_0^2 \Delta (u^{(n+1)} - u^{(n)}), \label{eq:cont_bdf2_u}
\end{align}
where $A \geq 1/16$ is a stabilization parameter that ensures the modified energy stability.

The stabilized BDF2 scheme has the same entropy term as the first-order scheme. The time difference and the stabilization change only the primal functional. Given $u^{(n)}$ and $u^{(n-1)}$ with $\mathrm{mean}(u^{(n)}) = \mathrm{mean}(u^{(n-1)})$, the PDHG iteration for $u^{(n+1)}$ is
\begin{align*}
    \frac{\mu^{k+1} - \mu^k}{\delta} &= -\tanh\left(\frac{\mu^{k+1}}{2}\right) + u^k, \\
    \bar{\mu}^{k+1} &= 2\mu^{k+1} - \mu^k, \\
    \frac{u^{k+1} - u^k}{\tau} &= -(-\Delta)^{-1} \frac{3u^{k+1} - 4u^{(n)} + u^{(n-1)}}{2\Delta t} + \epsilon^2 \Delta u^{k+1} \\*
    &\qquad + \theta_0 (2u^{(n)} - u^{(n-1)}) + A \dt \theta_0^2 \Delta(u^{k+1} - u^{(n)}) - \bar{\mu}^{k+1} \\*
    &\qquad - \frac{1}{|\Omega|} \int_\Omega \left( \theta_0 (2u^{(n)} - u^{(n-1)}) - \bar{\mu}^{k+1} \right) \mathrm{d}x.
\end{align*}

The dual update is unchanged. In the primal equation, the coefficients of $(-\Delta)^{-1}$ and $-\Delta$ become $3/(2\Delta t)$ and $\epsilon^2+A\Delta t\,\theta_0^2$, respectively. Remark~\ref{rem:bdf2} gives the corresponding convergence result.

\section{Convergence Analysis}\label{sec_3}

We first establish convergence of the primal and dual iterates by means of a Lyapunov functional that measures their errors. Under additional assumptions, we then prove Q-linear convergence of this functional.

\subsection{Convergence of the primal-dual iteration}\label{subsec:3.1}

At a fixed time level $n + 1$, let $(\hat{u}, \hat{\mu})$ solve \eqref{eq:kkt_u}--\eqref{eq:kkt_mu}. We define the errors by
\begin{equation}\notag
    e_u^k = u^k - \hat{u}, \quad e_\mu^k = \mu^k - \hat{\mu}, \quad e_{\bar{\mu}}^k = \bar{\mu}^k - \hat{\mu}.
\end{equation}
Subtracting the stationary dual condition \eqref{eq:kkt_mu} from the iterative dual update \eqref{eq:cont_iter_dual}, we obtain the dual error equation:
\begin{equation} \label{eq:err_dual}
    \frac{e_\mu^{k+1} - e_\mu^k}{\delta} + \eta^{k+1} = e_u^k,\qquad \text{with}\quad \eta^{k+1} := \tanh\left(\frac{\mu^{k+1}}{2}\right) - \tanh\left(\frac{\hat{\mu}}{2}\right).
\end{equation}
Similarly, utilizing \eqref{eq:kkt_u} and \eqref{eq:cont_iter_primal}, we get
\begin{equation} \label{eq:err_primal}
    \frac{e_u^{k+1} - e_u^k}{\tau} = -\frac{1}{\Delta t} (-\Delta)^{-1} e_u^{k+1} + \epsilon^2 \Delta e_u^{k+1} - e_{\bar{\mu}}^{k+1} + \frac{1}{|\Omega|} \int_\Omega e_{\bar{\mu}}^{k+1} \, \mathrm{d}x.
\end{equation}
Taking the $L^2$ inner product of \eqref{eq:err_dual} with $e_\mu^{k+1}$ yields
\begin{equation} \label{eq:inner_dual}
    \frac{1}{\delta} \langle e_\mu^{k+1} - e_\mu^k, e_\mu^{k+1} \rangle_\Omega + \langle \eta^{k+1}, e_\mu^{k+1} \rangle_\Omega = \langle e_u^k, e_\mu^{k+1} \rangle_\Omega,
\end{equation}
while taking the $L^2$ inner product of \eqref{eq:err_primal} with $e_u^{k+1}$, we obtain
\begin{equation} \label{eq:inner_primal}
    \frac{1}{\tau} \langle e_u^{k+1} - e_u^k, e_u^{k+1} \rangle_\Omega + \frac{1}{\Delta t} \|e_u^{k+1}\|_{-1}^2 + \epsilon^2 \|\nabla e_u^{k+1}\|^2 = -\langle e_{\bar{\mu}}^{k+1}, e_u^{k+1} \rangle_\Omega.
\end{equation}
In the derivation of \eqref{eq:inner_primal}, we have used the fact that $\mathrm{mean}(e_u^{k+1})=0$.

We add \eqref{eq:inner_dual} and \eqref{eq:inner_primal} and use $2\langle a - b, a\rangle_\Omega = \|a\|^2 - \|b\|^2 + \|a - b\|^2$. For the coupling term
\begin{equation*}
    S = \langle e_u^k, e_\mu^{k+1} \rangle_\Omega - \langle e_{\bar{\mu}}^{k+1}, e_u^{k+1} \rangle_\Omega,
\end{equation*}
the extrapolation formula gives
\begin{align*}
    S &= \langle e_u^k, e_\mu^{k+1} \rangle_\Omega - \langle 2e_\mu^{k+1} - e_\mu^k, e_u^{k+1} \rangle_\Omega \\
      &= -\left( \langle e_u^{k+1}, e_\mu^{k+1} \rangle_\Omega - \langle e_u^k, e_\mu^k \rangle_\Omega \right) - \langle e_u^{k+1} - e_u^k, e_\mu^{k+1} - e_\mu^k \rangle_\Omega.
\end{align*}
The cross terms in $S$ give the following Lyapunov functional
\begin{equation}\label{eq:lyapu_func}
    V^k = \frac{1}{2\delta}\|e_\mu^k\|^2 + \frac{1}{2\tau}\|e_u^k\|^2 + \langle e_u^k, e_\mu^k \rangle_\Omega.
\end{equation}
Substituting the expansion of $S$ into the sum of \eqref{eq:inner_dual} and \eqref{eq:inner_primal} gives
\begin{equation} \label{eq:descent_main}
    V^{k+1} - V^k + \mathcal{D}_{\mathrm{num}}^{k+1} = - \Big( \langle \eta^{k+1}, e_\mu^{k+1} \rangle_\Omega + \frac{1}{\Delta t}\|e_u^{k+1}\|_{-1}^2 + \epsilon^2 \|\nabla e_u^{k+1}\|^2 \Big), \quad \forall\, k \geq 0,
\end{equation}
where
\begin{equation}
    \mathcal{D}_{\mathrm{num}}^{k+1} = \frac{1}{2\delta}\|e_\mu^{k+1}-e_\mu^k\|^2 + \frac{1}{2\tau}\|e_u^{k+1}-e_u^k\|^2 + \langle e_u^{k+1}-e_u^k, e_\mu^{k+1}-e_\mu^k \rangle_\Omega.
\end{equation}

\begin{remark}\label{Rem:3.1}
By the Mean Value Theorem, we find that
\begin{align}
\eta^{k+1} =  \frac{1}{2} \int_0^1 \mathrm{sech}^2\Big(\frac{s}{2}\mu^{k+1}+\frac{1-s}{2}\hat{\mu}\Big) e_\mu^{k+1}\,\mathrm{d}s,
\label{dual-diff}
\end{align}
which implies
\begin{equation} \notag
    \langle \eta^{k+1}, e_\mu^{k+1} \rangle_\Omega \geq 0.
\end{equation}
As a consequence, the right-hand side of \eqref{eq:descent_main} is non-positive. Next, under the stability condition
$$\tau \delta < 1,$$
we can apply the Cauchy--Schwarz inequality and conclude that
\begin{equation}\label{eq:coer_V}
    C_2 (\|e_u^k\|^2 + \|e_\mu^k\|^2) \leq V^k \leq C_1 (\|e_u^k\|^2 + \|e_\mu^k\|^2),
\end{equation}
for some constants $C_1, C_2 > 0$ that depend explicitly on $\tau$ and $\delta$, for example,
$$
C_1 = \max \Big\{ \frac12 + \frac{1}{2\delta}, \ \frac12 + \frac{1}{2\tau} \Big\}, \quad C_2 = \big( 1 - \sqrt{\tau \delta} \big) \min \Big\{ \frac{1}{2\delta}, \, \frac{1}{2\tau} \Big\}.
$$
Similarly, with $\tau \delta \leq 1$, the Cauchy--Schwarz inequality easily implies   $$\mathcal{D}_{\mathrm{num}}^{k+1} \geq 0.$$
\end{remark}

Next, we establish an estimate of the $H^2$-seminorm for the primal iteration error.

\begin{lemma}\label{lemma:H2_estimate}
    Assume that $\delta\tau < 1$. Then we have
    \begin{equation}
        \|\Delta e_u^{k+1}\| \leq \frac{1}{\epsilon^2} \left[ \left(\frac{1}{\tau} + 3\right) \sqrt{\frac{V^0}{C_2}} + C_{\mathrm{P}} \sqrt{\frac{V^0}{\Delta t}} \right], \quad \forall\, k \ge 0,\label{H2-es}
    \end{equation}
    where $C_2 > 0$ is the constant that appears in \eqref{eq:coer_V}, and $C_{\mathrm{P}}$ denotes the constant in the Poincar\'{e}--Wirtinger inequality \eqref{PW}.
\end{lemma}
\begin{proof}
    To establish the $H^2$-estimate, we isolate the highest-order derivative term from the primal error equation \eqref{eq:err_primal} and obtain
    \begin{align}
        \epsilon^2 \|\Delta e_u^{k+1}\| &\leq \frac{1}{\tau} \|e_u^{k+1} - e_u^k\| + \frac{1}{\Delta t} \|(-\Delta)^{-1} e_u^{k+1}\| + \left\|e_{\bar{\mu}}^{k+1} - \frac{1}{|\Omega|} \int_\Omega e_{\bar{\mu}}^{k+1} \, \mathrm{d}x\right\| \notag \\
        &\leq \frac{1}{\tau} \|e_u^{k+1} - e_u^k\| + \frac{1}{\Delta t} \|(-\Delta)^{-1} e_u^{k+1}\| + \|e_{\bar{\mu}}^{k+1}\|. \label{eq:L2_bound_H2}
    \end{align}
Because $V^{k+1} + \mathcal{D}_{\mathrm{num}}^{k+1} \leq V^k$ and $\mathcal{D}_{\mathrm{num}}^{k+1} \geq 0$ for $k \geq 0$ (cf. Remark~\ref{Rem:3.1}), by iteration, we find $V^{k+1} + \mathcal{D}_{\mathrm{num}}^{k+1} \leq V^0$. In analogy to \eqref{eq:coer_V}, under the condition $\delta \tau < 1$, the above estimate implies  $C_2 \|e_u^{k+1} - e_u^k\|^2 \leq \mathcal{D}_{\mathrm{num}}^{k+1} \leq V^0$, so that
    \begin{equation} \label{eq:bound_term1}
        \frac{1}{\tau}\|e_u^{k+1} - e_u^k\| \leq \frac{1}{\tau}\sqrt{\frac{V^0}{C_2}},
    \end{equation}
where $C_2 > 0$ is the constant that appears in \eqref{eq:coer_V}. Recalling the definition of the extrapolation step $e_{\bar{\mu}}^{k+1} = 2e_\mu^{k+1} - e_\mu^k$, we see that
    \begin{equation*}
        \|e_{\bar{\mu}}^{k+1}\| \leq 2\|e_\mu^{k+1}\| + \|e_\mu^k\| \leq 3 \max_{i \in \{k, k+1\}} \|e_\mu^i\|.
    \end{equation*}
From \eqref{eq:coer_V}, we get $C_2 \|e_\mu^i\|^2 \leq V^i \leq V^0$ for all $i \ge 0$. Consequently, it holds
    \begin{equation} \label{eq:bound_term3}
        \|e_{\bar{\mu}}^{k+1}\| \leq 3\sqrt{\frac{V^0}{C_2}}.
    \end{equation}
Next, from \eqref{eq:descent_main} and Remark~\ref{Rem:3.1}, we also find that
    \begin{equation*}
        \frac{1}{\Delta t}\|e_u^{k+1}\|_{-1}^2 \leq V^0,
    \end{equation*}
which together with the Poincar\'e--Wirtinger inequality \eqref{PW}
    \begin{equation*}
        \|(-\Delta)^{-1} e_u^{k+1}\| \leq C_{\mathrm{P}} \|e_u^{k+1}\|_{-1}
    \end{equation*}
yields
    \begin{equation} \label{eq:bound_term2}
        \frac{1}{\Delta t} \|(-\Delta)^{-1} e_u^{k+1}\| \leq \frac{C_{\mathrm{P}}}{\Delta t} \|e_u^{k+1}\|_{-1} \leq \frac{C_{\mathrm{P}}}{\Delta t} \sqrt{\Delta t V^0} = C_{\mathrm{P}} \sqrt{\frac{V^0}{\Delta t}}.
    \end{equation}
Substituting the bounds \eqref{eq:bound_term1}, \eqref{eq:bound_term3} and \eqref{eq:bound_term2} into \eqref{eq:L2_bound_H2}, we arrive at the conclusion \eqref{H2-es}.
\end{proof}

\begin{theorem}[Global convergence]\label{th:global_conv}
Assume that $\tau \delta < 1$ and the initial guess $(u^0, \mu^0)$ satisfies \eqref{ini-guess} with $u^0 = u^{(n)}$. Then the sequence $\{V^k\}$ is nonincreasing and convergent. Moreover, as $k \to \infty$, $u^k \to \hat{u}$ strongly in $H^1(\Omega)$ and $L^\infty(\Omega)$, and $\mu^k \rightharpoonup \hat{\mu}$ in $L^2(\Omega)$.
\end{theorem}

\begin{proof}
By \eqref{eq:descent_main},
    \begin{equation} \label{eq:descent_full}
        V^{k+1} - V^k \leq - \mathcal{D}_{\mathrm{num}}^{k+1} - \langle \eta^{k+1}, e_\mu^{k+1} \rangle_\Omega - \left( \frac{1}{\Delta t}\|e_u^{k+1}\|_{-1}^2 + \epsilon^2 \|\nabla e_u^{k+1}\|^2 \right).
    \end{equation}
It follows from Remark~\ref{Rem:3.1} that $0 \leq V^{k+1} \leq V^k$. Hence, $\{V^k\}$ is convergent. Summing up \eqref{eq:descent_full}, we obtain
    \begin{equation} \label{eq:sum_descent}
        V^{k+1} + \sum_{i=0}^k \mathcal{D}_{\mathrm{num}}^{i+1} + \sum_{i=0}^k \left( \frac{1}{\Delta t}\|e_u^{i+1}\|_{-1}^2 + \epsilon^2 \|\nabla e_u^{i+1}\|^2 \right) \leq V^0, \quad \forall\, k\geq 0.
    \end{equation}
    Since $V^0$ is finite and $V^{k+1},\, \mathcal{D}_{\mathrm{num}}^{k+1} \geq 0$, we can conclude
    \begin{align}
        \lim_{k \to \infty} \mathcal{D}_{\mathrm{num}}^{k+1} &= 0, \label{eq:lim_Dnum} \\
        \lim_{k \to \infty} \left( \frac{1}{\Delta t}\|e_u^{k+1}\|_{-1}^2 + \epsilon^2 \|\nabla e_u^{k+1}\|^2 \right) &= 0. \label{eq:lim_Dphys}
    \end{align}

    We first address the convergence of the primal variable $u^k$.
    From \eqref{eq:lim_Dphys}, the fact \mbox{$\mathrm{mean}(e_u^{k+1})=0$}  and the Poincar\'{e}--Wirtinger inequality \eqref{PW}, we see that
    $$
    \lim_{k \to \infty} \|e_u^{k+1}\|_{H^1(\Omega)}^2 = 0,
    $$
that is, $u^k \to \hat{u}$ strongly in $H^1(\Omega)$. Recalling Lemma~\ref{lemma:H2_estimate}, we also find $u^k \to \hat{u}$ weakly in $H^2(\Omega)$.
For $d = 2, 3$ we use the Gagliardo--Nirenberg inequality for zero-mean functions in $H^2_{\mathrm{per}}(\Omega)$ (cf. \cite[Theorem 5.8]{adams2003sobolev}),
    \begin{equation}
        \|e_u^{k}\|_\infty \leq C_{\mathrm{GN}} \|e_u^{k}\|^{1-\frac{d}{4}} \|\Delta e_u^{k}\|^{\frac{d}{4}},
        \label{GN}
    \end{equation}
where $C_{\mathrm{GN}}$ depends only on $\Omega$. The uniform $H^2$ bound and convergence in $L^2$ thus give $u^k \to \hat{u}$ in $L^\infty(\Omega)$.

Applying \eqref{eq:coer_V} to the increments and using \eqref{eq:lim_Dnum}, we obtain
    \begin{equation}
        \lim_{k \to \infty} \|e_\mu^{k+1} - e_\mu^k\| = 0.\label{conv-emu}
    \end{equation}
It follows from \eqref{eq:err_dual} and \eqref{conv-emu} that $\eta^{k+1} \to 0$ in $L^2(\Omega)$.
Given any subsequence, we may extract a further subsequence along which $\tanh(\mu^k/2) \to \hat{u}$ almost everywhere.
Since $|\hat{u}| < 1$, continuity of $\mathrm{arctanh}$ yields $\mu^k \to \hat{\mu}$ almost everywhere along this subsequence.
By \eqref{eq:coer_V}, the uniform $L^2$ bound gives uniform integrability in $L^1(\Omega)$, so the convergence also holds in $L^1(\Omega)$.
Testing against bounded functions and using their density in $L^2(\Omega)$, we obtain weak $L^2$ convergence along the same subsequence.
As the limit is independent of the subsequence, the full sequence satisfies $\mu^k \rightharpoonup \hat{\mu}$ in $L^2(\Omega)$.
\end{proof}
\begin{remark}\label{rm:inimu}
We note that the weak limit $\hat{\mu}$ is independent of the initial guess $\mu^0 \in L^\infty_{\mathrm{per}}(\Omega)$.
\end{remark}

For the convergence rate, we impose a uniform separation condition.

\begin{assumption}[Strict separation property]\label{assump:separation}
Assume that there exists $\delta_0 \in (0, 1)$ independent of $n$ and $\Delta t$ such that the exact time-discrete solutions satisfy
\begin{equation}
    \|u^{(n)}\|_\infty \leq 1 - \delta_0, \quad 0 \leq n \leq \Big\lfloor \frac{T}{\dt} \Big\rfloor.
    \notag
\end{equation}
The constant $\delta_0$ may depend on the initial data and physical parameters. Then $\|\hat{\mu}\|_\infty \leq 2 \mathrm{arctanh}(1 - \delta_0) =: M_0$. Let
\begin{equation}
    M^* := 2 \mathrm{arctanh}\left( 1 - \frac{\delta_0}{2} \right) > M_0,
    \notag
\end{equation}
so that $M^* > M_0$ is also independent of $n$ and $\Delta t$.
\end{assumption}

\begin{remark}
Uniform separation for the continuous equation is known in one and two dimensions \cite{abels2007convergence, cherfils2011cahn, GP2025, miranville2004robust}.
In three dimensions, only partial results are available \cite{abels2007convergence, GGW2018, miranville2004robust, Wu2022}.
We note that Proposition~\ref{thm:separation} only yields the strict separation property at a given time step, with $\delta_1$ possibly depending on $u^{(n)}$ and $\Delta t$. Hence, neither this proposition nor the above results for the continuous problem imply Assumption~\ref{assump:separation}, which requires a separation constant independent of $n$ and $\Delta t$.
The rate in Theorem~\ref{th:main_convergence} is conditional on this assumption in both $d=2$ and $d=3$. In the fully discrete case, $\delta_0$ must also be independent of $h$ (cf. Corollary~\ref{cor:mesh}).
\end{remark}

The following lemma provides an estimate on the Lyapunov functional $V^0$:

\begin{lemma} \label{lemma:initial_energy_detailed}
    Define the initial chemical potential by
    \begin{equation} \notag
        w^{(0)}
        :=
        -\epsilon^2\Delta u^{(0)}
        +\ln\left(\frac{1+u^{(0)}}{1-u^{(0)}}\right)
        -\theta_0u^{(0)}.
    \end{equation}
    Assume that $\|\nabla w^{(0)}\| \leq C_{\mathrm{w},0}$ for some constant $C_{\mathrm{w},0} > 0$ and $w^{(i)} \in H^3_{\mathrm{per}}(\Omega)$, $1 \le i \le \lfloor T/\dt\rfloor$. Let the primal-dual iterations \eqref{eq:cont_iter_dual}--\eqref{eq:cont_iter_primal} be initialized by setting $u^0 = u^{(n)}$ and $\mu^0 = \mu^{(n)}$. Under Assumption~\ref{assump:separation} and the algorithmic stability condition $\tau \delta < 1$, there exists a critical temporal step size $\Delta t_0 > 0$ such that, for any $\Delta t \leq \Delta t_0$, the Lyapunov functional $V^0$ satisfies
    \begin{equation} \notag
        V^0\leq C_{\mathrm{init}}\Delta t,
    \end{equation}
    where $C_{\mathrm{init}}>0$ is independent of the time-level index $n$ and the temporal step size $\Delta t$.
\end{lemma}
\begin{proof}
    Recall that $e_u^0 = u^{(n)}- \hat{u}$, where $\hat{u}=u^{(n+1)}$ is the exact semi-discrete solution at time $t_{n+1}$. By the definition of the convex-splitting scheme \eqref{eq:semi_scheme_u}--\eqref{eq:semi_scheme_w}, we have
    \begin{equation} \label{eq:evolution_relation}
        \frac{\hat{u} - u^{(n)}}{\Delta t} = \Delta \hat{w}, \quad \text{with} \quad \hat{w} = -\epsilon^2 \Delta \hat{u} + \ln \left( \frac{1+\hat{u}}{1-\hat{u}} \right) - \theta_0 u^{(n)}.
    \end{equation}
    The first equation in \eqref{eq:evolution_relation} gives $(-\Delta)^{-1}e_u^0 = \Delta t(\hat{w} - \mathrm{mean}(\hat{w}))$. Thus
    \begin{equation} \notag
        \|e_u^0\|_{-1}^2 = \|u^{(n)}-\hat{u}\|_{-1}^2 = (\Delta t)^2 \|\nabla \hat{w}\|^2.
    \end{equation}
    To bound $\|\nabla \hat{w}\|$, we analyze the sequence of semi-discrete solutions $\{(u^{(i)}, w^{(i)})\}$. Define
    $$F'(u) = \ln\Big(\frac{1+u}{1-u}\Big).$$
    We first treat the initial time step. By the definition of $w^{(0)}$ and the semi-discrete equation for $w^{(1)}$, we have
    \begin{equation} \notag
        w^{(1)}-w^{(0)}
        =
        -\epsilon^2\Delta\bigl(u^{(1)}-u^{(0)}\bigr)
        +F'\bigl(u^{(1)}\bigr)-F'\bigl(u^{(0)}\bigr).
    \end{equation}
    Testing with $-\Delta w^{(1)}$ in the duality between $H^1$ and $H^{-1}$ and
    using the identity $u^{(1)}-u^{(0)} = \Delta t\,\Delta w^{(1)}$, we obtain
    \begin{align*}
        &\frac12\left(\|\nabla w^{(1)}\|^2-\|\nabla w^{(0)}\|^2+\|\nabla(w^{(1)}-w^{(0)})\|^2\right)+\epsilon^2\Delta t\|\nabla\Delta w^{(1)}\|^2\\
        &\qquad +\frac{1}{\Delta t}\int_\Omega\left(F'\bigl(u^{(1)}\bigr)-F'\bigl(u^{(0)}\bigr)\right)\left(u^{(1)}-u^{(0)}\right)\,\mathrm{d}x=0.
    \end{align*}
    Since $F'$ increases monotonically, it follows that
    \begin{equation} \label{eq:first_step_w_bound}
        \frac12\left(
        \|\nabla w^{(1)}\|^2-\|\nabla w^{(0)}\|^2
        \right)
        +\epsilon^2\Delta t\|\nabla\Delta w^{(1)}\|^2
        \leq0.
    \end{equation}
    For $i\geq2$, taking the difference of the semi-discrete
    equations at the successive time levels $i$ and $i-1$ gives
    \begin{align*}
        w^{(i)}-w^{(i-1)}={}
        &-\epsilon^2\Delta\bigl(u^{(i)}-u^{(i-1)}\bigr)+F'\bigl(u^{(i)}\bigr)-F'\bigl(u^{(i-1)}\bigr)\\
        &\qquad -\theta_0\bigl(u^{(i-1)}-u^{(i-2)}\bigr).
    \end{align*}
    Testing with $-\Delta w^{(i)}$ in the same pairing and
    using $u^{(i)}-u^{(i-1)}=\Delta t\,\Delta w^{(i)}$, we obtain:
    \begin{align*}
        &\frac12\left(\|\nabla w^{(i)}\|^2-\|\nabla w^{(i-1)}\|^2+\|\nabla(w^{(i)}-w^{(i-1)})\|^2\right)+\epsilon^2\Delta t\|\nabla\Delta w^{(i)}\|^2\\
        &\qquad+\frac{1}{\Delta t}\int_\Omega\left(F'\bigl(u^{(i)}\bigr)-F'\bigl(u^{(i-1)}\bigr)\right)\left(u^{(i)}-u^{(i-1)}\right)\,\mathrm{d}x\\
        &\qquad=\theta_0\Delta t\left\langle\Delta w^{(i-1)},\Delta w^{(i)}\right\rangle_\Omega.
    \end{align*}
    The monotonicity of $F'$, together with the Cauchy--Schwarz inequality, yields
    \begin{equation} \notag
        \frac12\left(\|\nabla w^{(i)}\|^2-\|\nabla w^{(i-1)}\|^2\right)+\epsilon^2\Delta t\|\nabla\Delta w^{(i)}\|^2\leq\frac{\theta_0\Delta t}{2}\left(\|\Delta w^{(i)}\|^2+\|\Delta w^{(i-1)}\|^2\right).
    \end{equation}
    Combining this estimate with
    \eqref{eq:first_step_w_bound} and summing from $i=2$ to
    $m$, where $1\leq m\leq n+1$, we obtain
    \begin{equation} \label{eq:w_energy_sum}
        \frac12\|\nabla w^{(m)}\|^2+\epsilon^2\Delta t\sum_{i=1}^{m}\|\nabla\Delta w^{(i)}\|^2\leq\frac12\|\nabla w^{(0)}\|^2+\theta_0\Delta t\sum_{i=1}^{m}\|\Delta w^{(i)}\|^2.
    \end{equation}
    We now use the interpolation inequality $\|\Delta w^{(i)}\|^2\leq\eta\|\nabla\Delta w^{(i)}\|^2+C_\eta\|\nabla w^{(i)}\|^2$. Choosing $\eta>0$ sufficiently small such that $\theta_0\eta\leq \epsilon^2/2$, it follows from \eqref{eq:w_energy_sum} that:
    \begin{equation} \notag
        \|\nabla w^{(m)}\|^2\leq\|\nabla w^{(0)}\|^2+C_0\Delta t\sum_{i=1}^{m}\|\nabla w^{(i)}\|^2,
    \end{equation}
    where $C_0=2\theta_0C_\eta$.
    For $\Delta t\leq\Delta t_0:=1/(2C_0)$, applying the discrete Gronwall inequality and using $t_m\leq T$, we find
    \begin{equation} \notag
        \|\nabla w^{(m)}\|^2\leq2C_{\mathrm{w},0}^2\exp(2C_0T)=:C_{\mathrm{w}}^2,\qquad 1\leq m\leq \Big\lfloor \frac{T}{\dt} \Big\rfloor,
    \end{equation}
    where $C_{\mathrm{w}}>0$ is independent of $n$ and
    $\Delta t$.
    This implies  $\|\nabla\hat{w}\|=\|\nabla w^{(n+1)}\|\leq C_{\mathrm{w}}$, and consequently, $\|e_u^0\|_{-1}\leq C_{\mathrm{w}}\Delta t$.

    Taking the inner product of the first equation in \eqref{eq:evolution_relation} with $\hat{w}$ and using convex splitting, we obtain $E(\hat{u}) + \Delta t\|\nabla\hat{w}\|^2 \leq E(u^{(n)})$.
    Since $\Psi_{\mathrm{FH}} \geq -\theta_0/2$, it follows that $\|\nabla u^{(i)}\| \leq C_{\mathrm{E}} := \epsilon^{-1}(2E(u^{(0)}) + \theta_0|\Omega|)^{1/2}$ for all time levels.
    Consequently, $\|\nabla e_u^0\| \leq 2C_{\mathrm{E}}$.
    Since $e_u^0$ has zero mean,
    \begin{equation} \label{eq:interpolation_eu0}
        \|e_u^0\|^2 \leq \|e_u^0\|_{-1}  \|\na e_u^0\|  \leq (C_{\mathrm{w}} \Delta t)  (2C_{\mathrm{E}}) =: C_3 \Delta t.
    \end{equation}
On $[-1 + \delta_0, 1 - \delta_0]$, $F''(u) = 2/(1 - u^2) \leq 2/\delta_0$. Hence
    \begin{equation} \label{eq:bound_emu0_detailed}
        \|e_\mu^0\| = \|F'(\hat{u}) - F'(u^{(n)})\| \leq \frac{2}{\delta_0} \|e_u^0\| \leq \frac{2}{\delta_0} \big(C_3\Delta t\big)^{\frac12} =: C_4 (\Delta t)^{\frac12}.
    \end{equation}
    Substituting the error estimates \eqref{eq:interpolation_eu0} and \eqref{eq:bound_emu0_detailed} into the definition of the Lyapunov functional yields
    \begin{equation*}
        V^0 \leq \underbrace{ C_1 \left( C_4^2 + C_3 \right) }_{=:C_{\mathrm{init}}} \Delta t.
    \end{equation*}
    This completes the proof.
\end{proof}

\begin{theorem}[Global Q-linear convergence]
\label{th:main_convergence}
Under the hypotheses of Lemma~\ref{lemma:initial_energy_detailed}, including Assumption~\ref{assump:separation}, $\tau \delta < 1$ and initialization at $(u^{(n)}, \mu^{(n)})$, there exists $\Delta t^* \in (0, \Delta t_0]$ independent of $n$ such that, for $0 < \Delta t \leq \Delta t^*$,
    \begin{equation}
        V^{k+1} \leq \rho V^k, \quad k \geq 0.\notag
    \end{equation}
Here $\rho = (1 + \alpha)^{-1} \in (0, 1)$ depends only on $\epsilon, \delta_0, \tau, \delta$ and $\Delta t$.
\end{theorem}

\begin{proof}
Theorem~\ref{th:global_conv} gives $V^k \leq V^0$. Combining \eqref{eq:coer_V} and Lemmas~\ref{lemma:H2_estimate} and~\ref{lemma:initial_energy_detailed}, we obtain, for $k \geq 1$,
    \begin{align}
        \|e_u^k\| &\leq \sqrt{\frac{C_{\mathrm{init}}}{C_2}} (\Delta t)^{\frac12} =: C_5 (\Delta t)^{\frac12}, \label{eq:bound_L2} \\
        \|\Delta e_u^k\| &\leq \frac{\sqrt{C_{\mathrm{init}}}}{\epsilon^2} \left[ \left(\frac{1}{\tau} + 3\right)\frac{1}{\sqrt{C_2}} (\Delta t)^{\frac12} + C_{\mathrm{P}} \right] \leq C_6, \label{eq:bound_H2}
    \end{align}
where $C_6$ is independent of $n$ and $\Delta t$ for $\Delta t \leq \min\{1, \Delta t_0\}$. Substituting \eqref{eq:bound_L2} and \eqref{eq:bound_H2} into \eqref{GN} gives
    \begin{align} \label{eq:asymptotic_bound_GN}
        \|e_u^k\|_\infty &\leq C_{\mathrm{GN}} \left[ C_5 (\Delta t)^{\frac12} \right]^{1-\frac{d}{4}} (C_6)^{\frac{d}{4}} \notag \\
        &= \underbrace{ C_{\mathrm{GN}} C_5^{1-\frac{d}{4}} C_6^{\frac{d}{4}} }_{=: C_7} (\Delta t)^{\frac{4-d}{8}}, \quad \forall\, k \ge 1,
    \end{align}
where $C_7$ is uniform in $n$ and $\Delta t$. For $d = 2, 3$, set
    \begin{equation*}
        \Delta t^* = \min \left\{ 1, \Delta t_0, \left( \frac{\delta_0}{2C_7} \right)^{\frac{8}{4-d}} \right\}.
    \end{equation*}
If $\Delta t \leq \Delta t^*$, then \eqref{eq:asymptotic_bound_GN} and Assumption~\ref{assump:separation} give
    \begin{equation*}
        \|u^k\|_\infty \leq \|\hat{u}\|_\infty + \|e_u^k\|_\infty \leq (1 - \delta_0) + \frac{\delta_0}{2} = 1 - \frac{\delta_0}{2}, \quad \forall\, k \geq 1.
    \end{equation*}
The same bound holds for $u^0 = u^{(n)}$. Thus
    \begin{equation} \label{eq:u_bound_all}
        \|u^k\|_\infty \leq 1 - \frac{\delta_0}{2}, \quad \forall\, k \geq 0.
    \end{equation}

The dual update reads $\Phi(\mu^{k+1}) = \mu^k + \delta u^k$, where $\Phi(s) = s + \delta \tanh(s/2)$ is odd and strictly increasing. If $\|\mu^k\|_\infty \leq M^*$, then \eqref{eq:u_bound_all} gives
    \begin{equation*}
        \|\Phi(\mu^{k+1})\|_\infty \leq M^* + \delta \left( 1 - \frac{\delta_0}{2} \right) = \Phi(M^*).
    \end{equation*}
Since $\|\mu^0\|_\infty \leq M_0 < M^*$, induction yields
    \begin{equation} \label{eq:mu_bound_all}
        \|\mu^k\|_\infty \leq M^*, \quad \forall\,k \geq 0.
    \end{equation}

Both $\mu^{k+1}$ and $\hat{\mu}$ take values in $[-M^*, M^*]$. Hence \eqref{dual-diff} gives
    \begin{equation*}
        \langle \eta^{k+1}, e_\mu^{k+1} \rangle_\Omega \geq \gamma_{\mathrm{\mu}} \|e_\mu^{k+1}\|^2, \quad \text{where} \quad \gamma_{\mathrm{\mu}} = \frac{1}{2} \mathrm{sech}^2\left( \frac{M^*}{2} \right) > 0.
    \end{equation*}
The constant $\gamma_{\mathrm{\mu}}$ is independent of $n$ and $\Delta t$. Since $\|v\|^2 \leq \|v\|_{-1}\|\nabla v\|$ for zero-mean $v$, \eqref{eq:descent_main} and \eqref{eq:coer_V} yield
    \begin{equation} \label{eq:strict_descent}
        V^{k+1} - V^k \leq - \gamma_{\mathrm{\mu}} \|e_\mu^{k+1}\|^2 - \frac{2\epsilon}{\sqrt{\Delta t}} \|e_u^{k+1}\|^2 \leq - \alpha V^{k+1},
        \qquad \forall\, k \geq 0,
    \end{equation}
    with the constant
    \begin{equation*}
        \alpha = C_1^{-1} \min \left( \gamma_{\mathrm{\mu}}, \frac{2\epsilon}{\sqrt{\Delta t}} \right) > 0.
    \end{equation*}
Here $C_1$ is given in \eqref{eq:coer_V}. Rearranging \eqref{eq:strict_descent} gives $V^{k+1} \leq (1 + \alpha)^{-1}V^k$.
\end{proof}

\begin{remark}[R-linear convergence of the iterates]
    It follows from \eqref{eq:coer_V} that $\|e_u^k\| + \|e_\mu^k\| \leq C\rho^{k/2}$.
    Combining the uniform bound \eqref{eq:bound_H2} with $\|\nabla e_u^k\|^2 \leq \|e_u^k\|\|\Delta e_u^k\|$ and the interpolation inequality \eqref{GN}, we obtain $\|\nabla e_u^k\| \leq C\rho^{k/4}$ and $\|e_u^k\|_\infty \leq C\rho^{k(4 - d)/8}$ for $k \geq 1$.
\end{remark}

\begin{remark}[Extension to BDF2] \label{rem:bdf2}
    Let $u^{(n-1)}, u^{(n)} \in H^2_{\mathrm{per}}(\Omega)$ have the same mean, and suppose that \eqref{eq:cont_bdf2_mu}--\eqref{eq:cont_bdf2_u} admit a strictly separated solution $\hat{u} \in H^2_{\mathrm{per}}(\Omega)$.
    As before, we set $\hat{\mu} = 2 \mathrm{arctanh}(\hat{u})$.
    Upon subtracting the stationary equations from the iteration, the history terms cancel and the dual error again satisfies \eqref{eq:err_dual}.
    We write $B = -\Delta$ on the zero-mean subspace and $P_0 v = v - \mathrm{mean}(v)$.
    The primal error equation takes the form
    \begin{equation}
        \left( \frac{1}{\tau} I + a B^{-1} + b B \right) e_u^{k+1} = \frac{1}{\tau} e_u^k - P_0 e_{\bar{\mu}}^{k+1} =: r^k,
        \notag
    \end{equation}
    where $(a, b) = (1/\Delta t, \epsilon^2)$ for the first-order scheme and $(a, b) = (3/(2\Delta t), \epsilon^2 + A \Delta t\,\theta_0^2)$ for BDF2.
    Integrating the BDF2 time step shows that $\hat{u}$ has the same mean as the two history values. The primal update preserves this mean at each iteration, so $e_u^k$ has zero mean.
    Identity \eqref{eq:descent_main} then holds with $a\|e_u^{k+1}\|_{-1}^2 + b\|\nabla e_u^{k+1}\|^2$ as the primal dissipation.
    For $\tau \delta < 1$, this identity and \eqref{eq:coer_V} bound $\|r^k\|$ uniformly in $k$. On a mode of $B$ with eigenvalue $\lambda > 0$, the multiplier $\tau^{-1} + a/\lambda + b\lambda$ is at least $b\lambda$. Hence $\|B e_u^{k+1}\| \leq b^{-1} \|r^k\|$, and the proof of Theorem~\ref{th:global_conv} applies.

    For the convergence rate, we assume uniform separation as in Assumption~\ref{assump:separation} for the scheme under consideration.
    If $\tau \delta < 1$ and $(u^0, \mu^0) = (u^{(n)}, \mu^{(n)})$, then \eqref{eq:coer_V} gives $V^0 \leq 4C_1|\Omega|(1 + M_0^2)$.
    Since the multiplier is also at least $2\sqrt{ab}$, \eqref{eq:coer_V} and $V^{k+1} \leq V^k \leq V^0$ give
    \begin{equation}
        \max \left\{ 2\sqrt{ab} \, \|e_u^{k+1}\|, \ b \|B e_u^{k+1}\| \right\}
        \leq \|r^k\| \leq \left( \frac{1}{\tau} + 3 \right) \sqrt{\frac{V^0}{C_2}}.
        \notag
    \end{equation}
    As $a \geq 1/\Delta t$ and $b \geq \epsilon^2$, it follows that $\|e_u^{k+1}\| \leq C\sqrt{\Delta t}$ and $\|B e_u^{k+1}\| \leq C$.
    The interpolation inequality \eqref{GN} then gives \eqref{eq:asymptotic_bound_GN} without the initial energy estimate of Lemma~\ref{lemma:initial_energy_detailed}.
    For sufficiently small $\Delta t$, the remaining steps in the proof of Theorem~\ref{th:main_convergence} yield the same contraction bound.
\end{remark}

\begin{remark}
For fixed $\delta_0, \tau, \delta$, the bound on $\rho$ is independent of $\Delta t$ once $2\epsilon/\sqrt{\Delta t} \geq \gamma_{\mathrm{\mu}}$. A smaller separation constant $\delta_0$ reduces $\gamma_{\mathrm{\mu}}$ and weakens the bound. Section~\ref{sec_4} examines how the observed rates depend on the parameters.
\end{remark}

\subsection{Extension to the fully discrete framework}\label{subsec:3.2}

We now consider the periodic cell-centered finite difference discretization on $\Omega = (0, L)^d$ with $d = 2, 3$ and $h = L/N$ (cf. \cite{chen2023uniquely, CJ3W2022, chen2019, wise2010, wise2009}).
The discrete inner product is $\langle v, w \rangle_\Omega := h^d \sum_{\boldsymbol{i}} v_{\boldsymbol{i}} w_{\boldsymbol{i}}$, with induced norm $\|\cdot\|_{2,h}$.
We write $B_h = -\Delta_h$ on the zero-mean subspace. Its Fourier eigenvalues are given by
\begin{equation}
    \lambda_{\boldsymbol{m}} = \frac{4}{h^2} \sum_{j=1}^d \sin^2 \left( \frac{\pi m_j}{N} \right),
    \quad -\frac{N}{2} \leq m_j < \frac{N}{2}, \quad \boldsymbol{m} \neq \boldsymbol{0}.
    \notag
\end{equation}

\begin{corollary}[Mesh-independent contraction]\label{cor:mesh}
    Suppose that for either scheme the exact grid solutions satisfy Assumption~\ref{assump:separation} with $\delta_0$ independent of $h$, $n$ and $\Delta t$.
    For BDF2, assume also that the two starting values have the same mean. Fix $\tau, \delta > 0$ with $\tau \delta < 1$ and initialize the iteration by $u_h^0 = u_h^{(n)}$, $\mu_h^0 = 2 \mathrm{arctanh}(u_h^{(n)})$. Define
    \begin{equation}
        V_h^k = \frac{1}{2\delta} \|e_{\mu,h}^k\|_{2,h}^2 + \frac{1}{2\tau} \|e_{u,h}^k\|_{2,h}^2
        + \langle e_{u,h}^k, e_{\mu,h}^k \rangle_\Omega,
        \notag
    \end{equation}
    where the errors are measured relative to the exact solution of the current discrete step. There exists $\Delta t^* > 0$, independent of $h$ and $n$, such that for $\Delta t \leq \Delta t^*$,
    \begin{equation}
        V_h^{k+1} \leq \rho V_h^k, \quad \forall\, k \geq 0,
        \notag
    \end{equation}
    with the same mesh-independent factor $\rho$ as in Theorem~\ref{th:main_convergence}.
\end{corollary}

\begin{proof}
    By discrete summation by parts \cite{wise2009, guo2016, wang2011}, we obtain the discrete counterpart of \eqref{eq:descent_main} with $B_h$ and the coefficients in Remark~\ref{rem:bdf2}.
    Since $h^dN^d = |\Omega|$, uniform separation gives $V_h^0 \leq 4C_1|\Omega|(1 + M_0^2)$.
    The Fourier multiplier bounds in Remark~\ref{rem:bdf2} apply with the positive eigenvalues of $B_h$. Since $a \geq 1/\Delta t$ and $b \geq \epsilon^2$, they give
    \begin{equation}
        \|e_{u,h}^{k+1}\|_{2,h} \leq C \sqrt{\Delta t}, \qquad \|B_h e_{u,h}^{k+1}\|_{2,h} \leq C,
        \notag
    \end{equation}
    where $C$ is independent of $h$, $n$ and $\Delta t$.

    Given a real zero-mean grid function $v$, we denote by $p$ the real part of its trigonometric interpolant with the above frequencies.
    Then $p$ has zero mean and coincides with $v$ at the grid points.
    Since $(2\pi|\boldsymbol{m}|/L)^2 \leq (\pi^2/4)\lambda_{\boldsymbol{m}}$, Parseval's identity gives $\|p\| \leq \|v\|_{2,h}$ and $\|\Delta p\| \leq (\pi^2/4)\|B_h v\|_{2,h}$.
    Taking $v = e_{u,h}^{k+1}$ and applying \eqref{GN} to $p$ yields
    \begin{equation}
        \max_{\boldsymbol{i}} |(e_{u,h}^{k+1})_{\boldsymbol{i}}| \leq C (\Delta t)^{\frac{4-d}{8}}.
        \notag
    \end{equation}
    We choose $\Delta t^*$ so that $C(\Delta t^*)^{(4 - d)/8} \leq \delta_0/2$.
    The pointwise argument of Theorem~\ref{th:main_convergence} gives \eqref{eq:u_bound_all}--\eqref{eq:mu_bound_all} on the grid, hence the same lower bound $\gamma_{\mathrm{\mu}}$ for the dual derivative.
    Since $a/\lambda_{\boldsymbol{m}} + b\lambda_{\boldsymbol{m}} \geq 2\sqrt{ab} \geq 2\epsilon/\sqrt{\Delta t}$, the discrete descent identity gives \eqref{eq:strict_descent} with $V_h^k$ in place of $V^k$.
\end{proof}

\section{Numerical Experiments}\label{sec_4}

We use the periodic cell-centered differences of Section~\ref{subsec:3.2}, FFTs for the primal update and pointwise Newton iterations for the dual update. Unless stated otherwise, we start from $(u^{(n)}, \mu^{(n)})$ and stop when $\|u^{k+1} - u^k\|_\infty < \mathrm{Tol}$.
For the first-order scheme, multiplying \eqref{eq:cont_iter_primal} by $\tau$ gives the Fourier multiplier $[1 + \tau/(\Delta t\,\lambda_{\boldsymbol{m}}) + \tau \epsilon^2 \lambda_{\boldsymbol{m}}]^{-1}$ for the nonzero modes, while the zero mode is taken from $u^{(n)}$.
In the dual update, Newton's method is initialized at $\mu^k$ and terminated when the maximum absolute correction is below $10^{-13}$.
We set \texttt{rng(42,'twister')} at the start of each of Sections~4.1--4.3.
All experiments were performed in MATLAB R2025b (Update 5) on a desktop computer equipped with an Intel Core i5-13600KF processor and 32 GB of memory, running Windows 11 (version 25H2). All computations were carried out in double precision using the default MATLAB multithreading configuration, without GPU acceleration or the Parallel Computing Toolbox.

\clearpage
\subsection{Two-dimensional simulation of coarsening process}

We track coarsening, the number of PDHG iterations, the mass error and the distance to the pure states.
On a $256 \times 256$ grid in $\Omega = [0, 1]^2$, we take $\epsilon = 0.01$, $\theta_0 = 3$, $\Delta t = 0.001$ and $T = 4$.
We set $\delta = 10$, $\tau = 0.09$ and $\mathrm{Tol} = 10^{-7}$.
The initial field is $u_{i,j}^{(0)} = 0.15 + r_{i,j}$, where $r_{i,j}$ is uniformly distributed on $[-0.05, 0.05]$.

\begin{figure}[!htbp]
    \centering
    \includegraphics[width=0.80\textwidth]{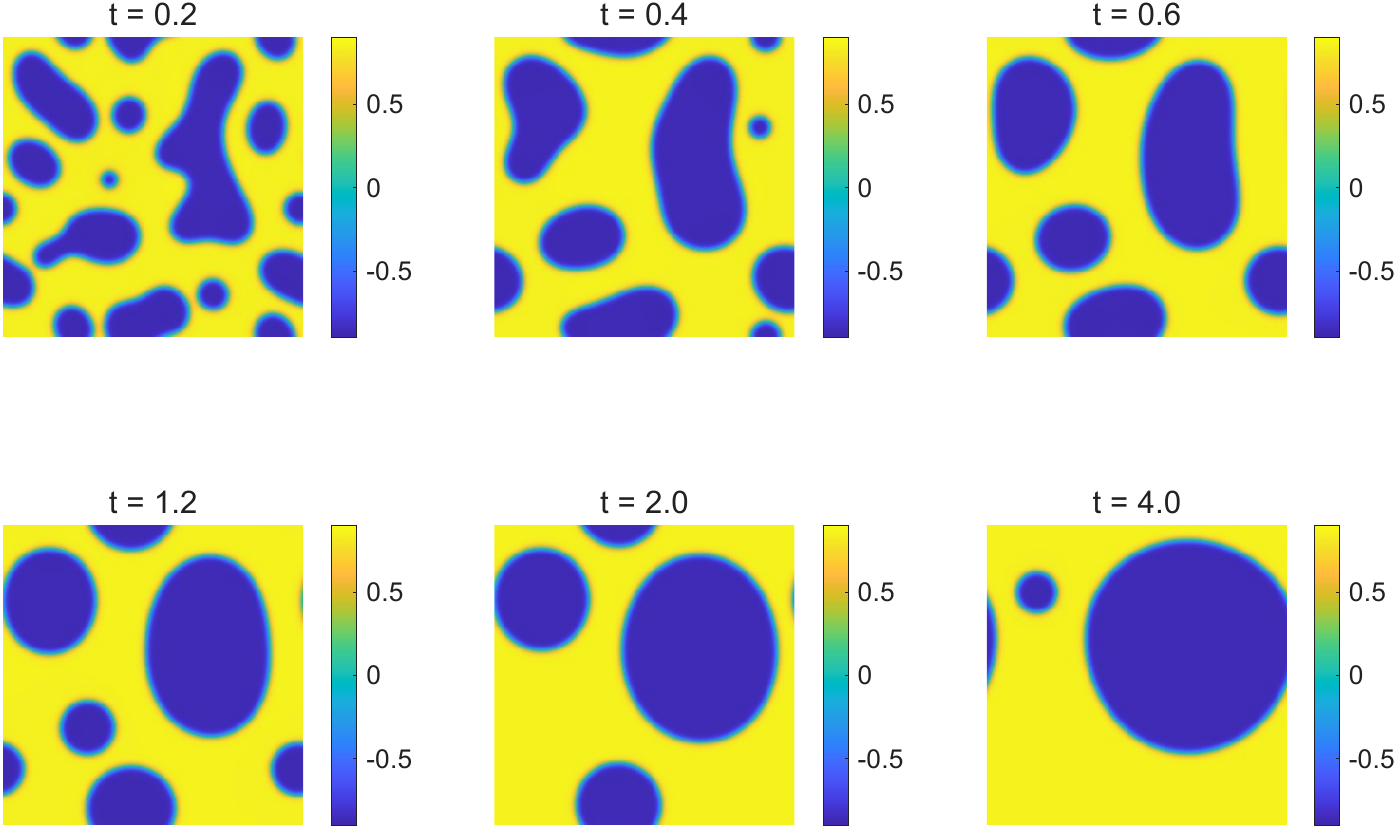}
    \caption{Snapshots of the 2D coarsening process at $t = 0.2, 0.4, 0.6, 1.2, 2.0, 4.0$.}
    \label{fig:exp2_snapshots}
\end{figure}

\begin{figure}[!htbp]
    \centering
    \includegraphics[width=0.94\textwidth]{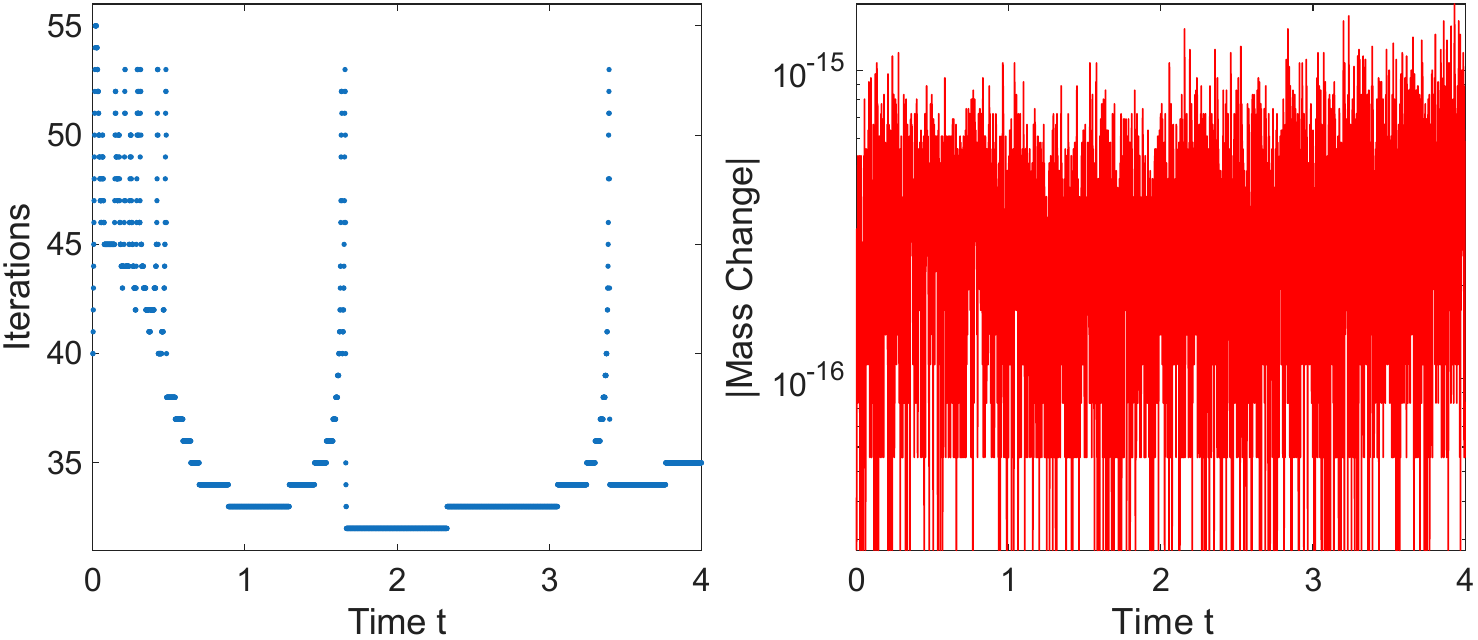}
    \caption{Algorithm performance diagnostics for the 2D simulation. Left: Number of inner iterations per time step. Right: Absolute mass variation $|M(u^{(n)}) - M(u^0)|, M(u^{(n)}):=\langle u^{(n)},1 \rangle_\Omega$.}
    \label{fig:exp2_metrics}
\end{figure}

\begin{figure}[!htbp]
    \centering
    \includegraphics[width=0.94\textwidth]{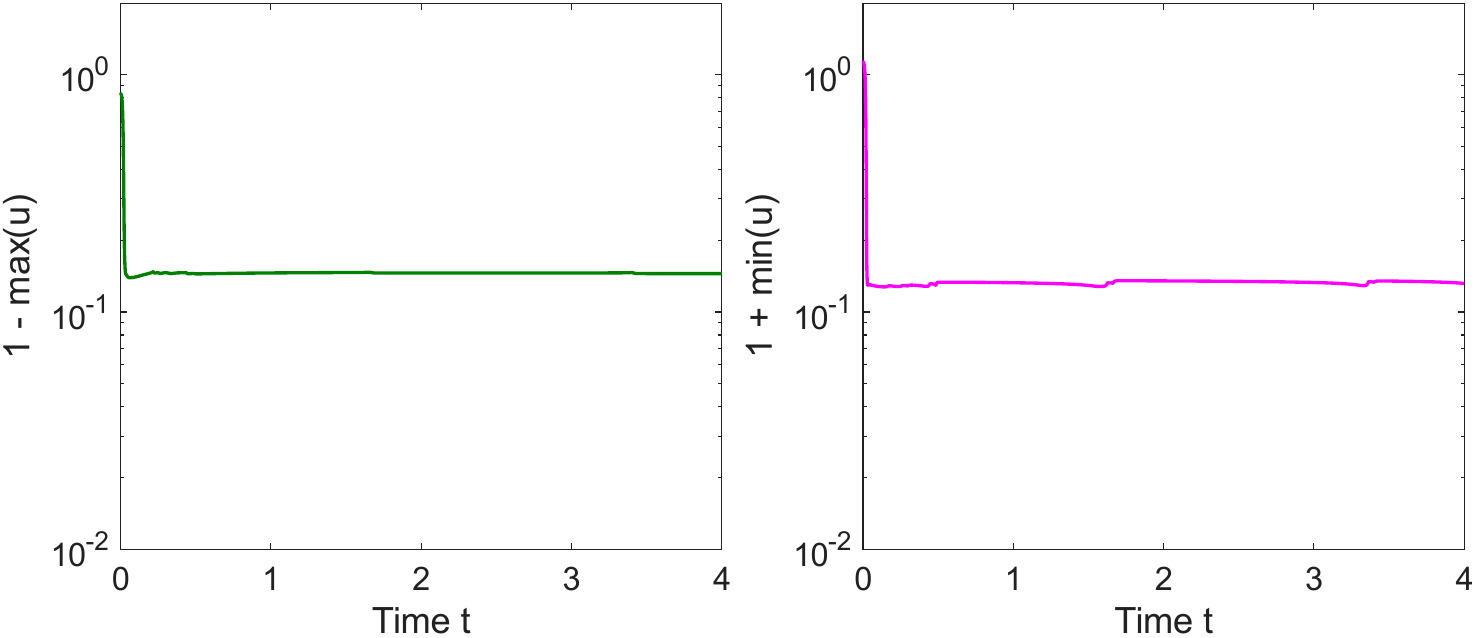}
    \caption{Evolution of the bounds. Left: Evolution of the distance to the upper bound $1 - \max(u)$. Right: Evolution of the distance to the lower bound $1 + \min(u)$.}
    \label{fig:exp2_bounds}
\end{figure}

Figs.~\ref{fig:exp2_snapshots}--\ref{fig:exp2_bounds} show coarsening, mass conservation to roundoff and positive distances to both pure states. The iteration count peaks at $55$ and stays at $35$ for the last $100$ steps.

\subsection{Three-dimensional simulation of coarsening process}

On a $64^3$ grid in $\Omega = [0, 1]^3$, we take $\epsilon = 0.015$, $\theta_0 = 3$, $\Delta t = 0.001$ and $T = 2$.
We set $u^{(0)}_{i,j,k} = 0.05(r_{i,j,k} - 0.5)$, with $r_{i,j,k}$ uniformly distributed on $[0, 1]$, and use $\delta = 10$, $\tau = 0.09$ and $\mathrm{Tol} = 10^{-7}$.

\begin{figure}[!htbp]
    \centering
    \includegraphics[width=0.85\textwidth]{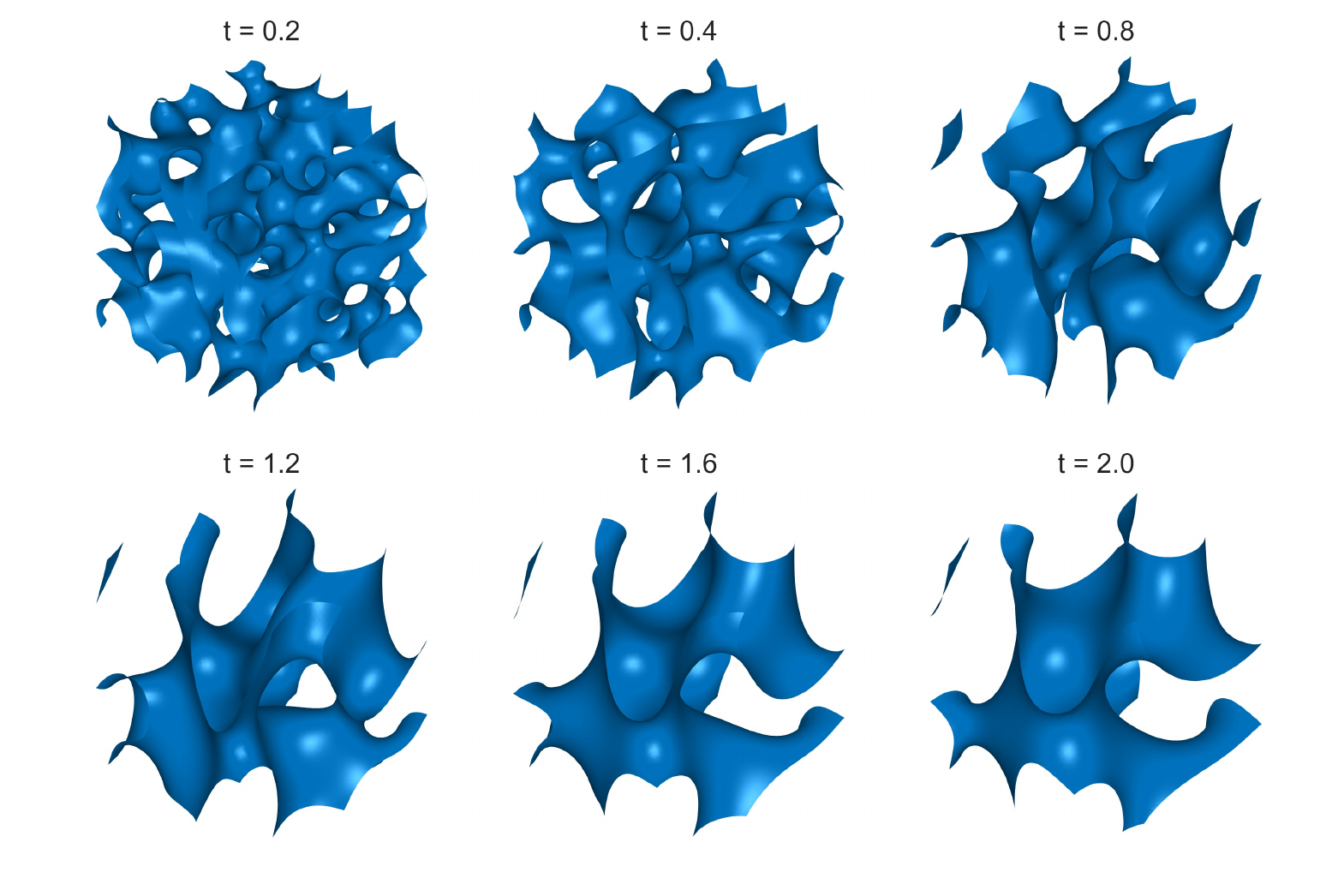}
    \caption{Zero-level sets of the phase field in three dimensions at $t = 0.2$, $0.4$, $0.8$, $1.2$, $1.6$ and $2.0$.}
    \label{fig:exp3_3d_snapshots}
\end{figure}

\begin{figure}[!htbp]
    \centering
    \includegraphics[width=0.85\textwidth]{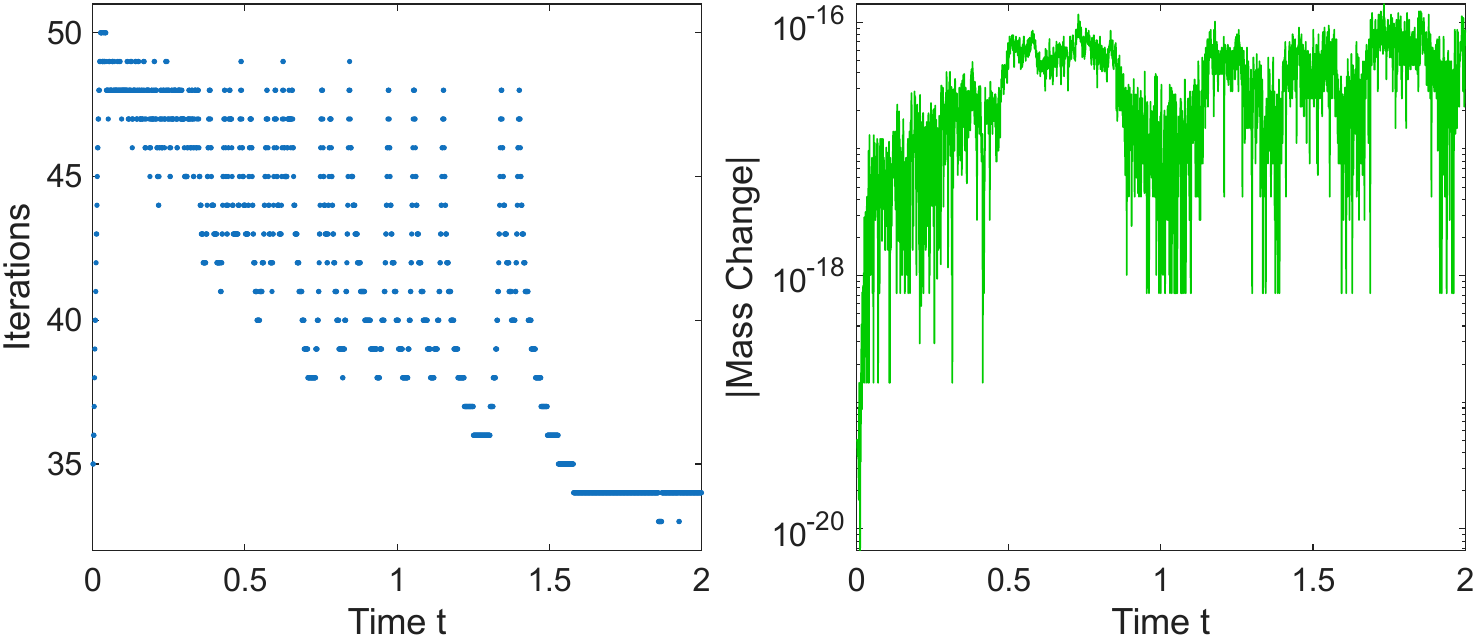}
    \caption{Algorithm performance diagnostics for the 3D simulation. Left: Number of inner iterations per time step. Right: Absolute mass variation $|M(u^{(n)}) - M(u^0)|$.}
    \label{fig:exp3_metrics_3d}
\end{figure}

Fig.~\ref{fig:exp3_3d_snapshots} shows the coarsening of the zero-level set. Over the last $100$ steps the solver takes $33$ or $34$ iterations per step. The mass error stays at roundoff level (Fig.~\ref{fig:exp3_metrics_3d}).

\subsection{Parameter sensitivity and mesh independence}

In this subsection, we examine the effect of the algorithmic step sizes on the PDHG iteration and compare the first-order and stabilized BDF2 schemes under mesh refinement.

We take $L = 1$, $h = L/N$, $\epsilon = 0.01$, $\theta_0 = 3$ and $\Delta t = 0.001$ on the periodic square $[0, L]^2$. For the step size tests, we prescribe
\begin{equation}
    u^{(n)}(x, y) = 0.6 \sin\left(\frac{2\pi x}{L}\right) \cos\left(\frac{4\pi y}{L}\right) + r(x, y),
    \notag
\end{equation}
where $r(x, y)$ is uniformly distributed on $[-0.05, 0.05]$. The same $64 \times 64$ perturbation is used for both step size tests. It is generated after the $32 \times 32$ sample.
The reference solution $u_{\mathrm{ref}}$ is computed using a Newton--Krylov method with a preconditioned conjugate gradient (PCG) tolerance of $10^{-14}$.
We initialize the solver at $u^{(n)}$ and use \eqref{eq:kkt_mu} to eliminate $\hat{\mu}$ from \eqref{eq:kkt_u}.
The solver is terminated when the discrete residual in the maximum norm falls below $10^{-13}$.
The attained residual norm is $1.74 \times 10^{-15}$.
All errors in this test are measured in the $L_h^2$-norm.

\begin{figure}[!htbp]
    \centering
    \begin{minipage}{0.48\textwidth}
        \centering
        \includegraphics[width=0.9\textwidth]{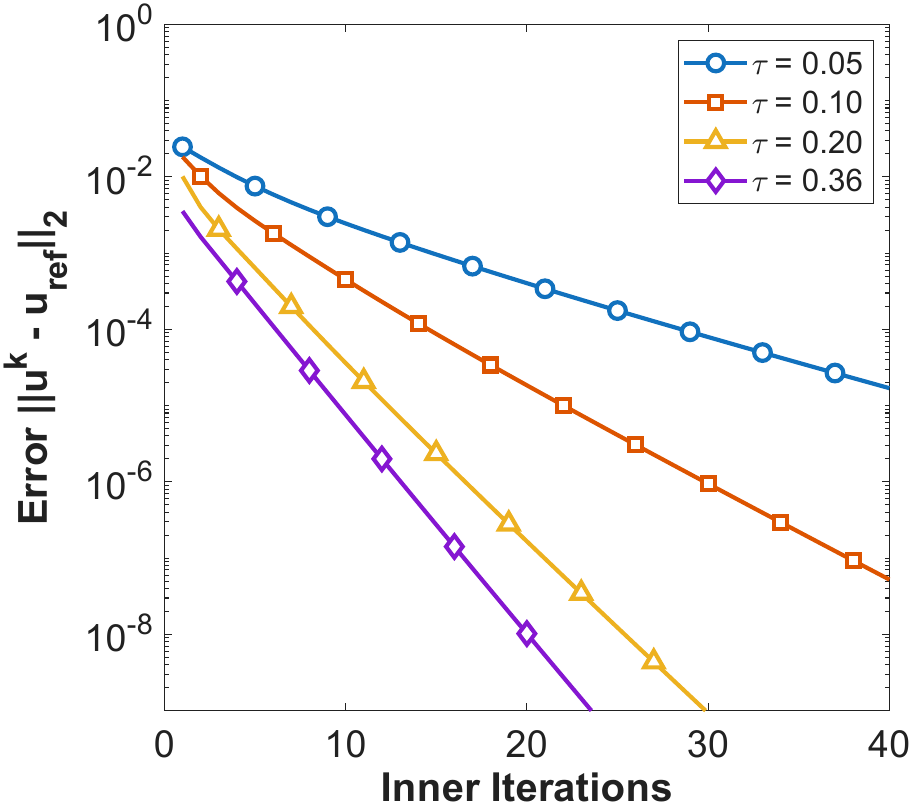}
        \caption{Convergence trajectories for varying primal step size $\tau$ (with fixed $\delta=2.5$).}
        \label{fig:vary_tau}
    \end{minipage}
    \hfill
    \begin{minipage}{0.48\textwidth}
        \centering
        \includegraphics[width=0.9\textwidth]{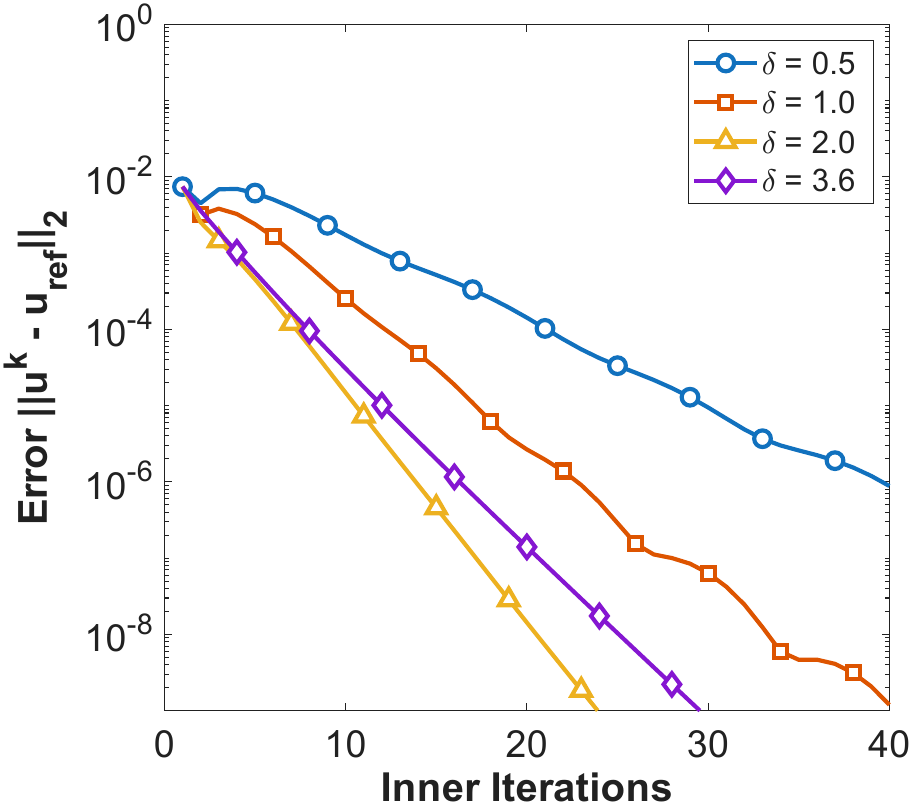}
        \caption{Convergence trajectories for varying dual step size $\delta$ (with fixed $\tau=0.25$).}
        \label{fig:vary_delta}
    \end{minipage}
\end{figure}

\begin{figure}[!htbp]
    \centering
    \includegraphics[width=0.91\textwidth]{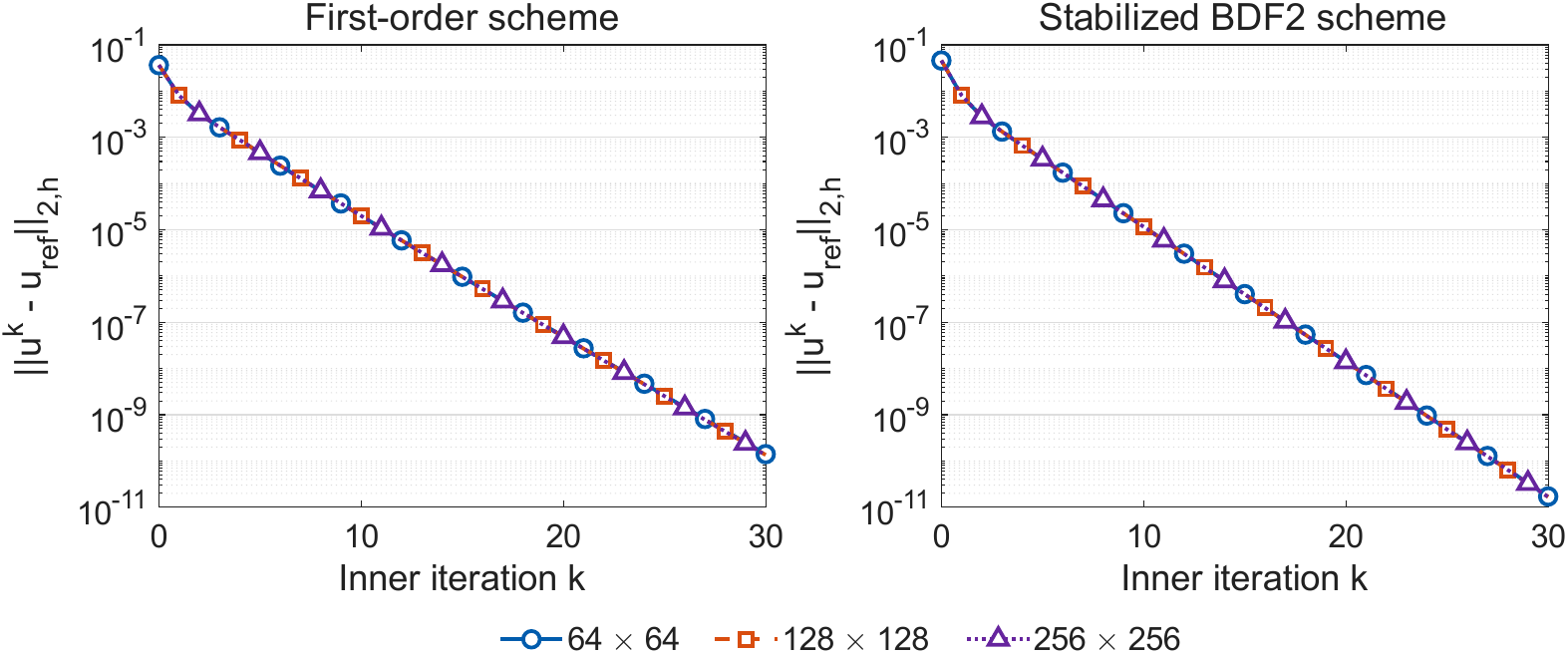}
    \caption{Convergence of the PDHG iteration under mesh refinement. The left panel shows the first-order scheme and the right panel the stabilized BDF2 scheme. In each case, the error is measured against the reference solution for the same scheme and grid.}
    \label{fig:mesh_iter}
\end{figure}

Fig.~\ref{fig:vary_tau} shows that the error decays more rapidly as $\tau$ increases from $0.05$ to $0.36$ for fixed $\delta = 2.5$.
For fixed $\tau = 0.25$, the error decays more rapidly for $\delta = 2$ than for $\delta = 3.6$ in the later iterations (see Fig.~\ref{fig:vary_delta}).
All the step sizes tested satisfy $\tau \delta < 1$.
To examine the effect of mesh refinement, we take $N = 64, 128, 256$ and set $u^{(0)}(x, y) = 0.6 \sin(2\pi x) \cos(4\pi y)$ on each grid.
We compute $u^{(1)}$ by the first-order scheme, then advance to the second time level by both schemes, taking $A = 1/16$ for BDF2.
The starting value $u^{(1)}$ and the reference solutions at the second time level are computed by the Newton--Krylov method, with projected residuals below $10^{-12}$ in the maximum norm.
In both cases, the PDHG iteration is initialized at $(u^{(1)}, \mu^{(1)})$ and run for $30$ iterations with $(\tau, \delta) = (0.25, 2.5)$. Fig.~\ref{fig:mesh_iter} shows that the error $\|u^k - u_{\mathrm{ref}}\|_{2,h}$ first falls below $10^{-8}$ at $k = 23$ for the first-order scheme and $k = 21$ for BDF2 on all three grids.
The largest observed ratios $V_h^{k+1}/V_h^k$ are $0.314$ and $0.292$, respectively, for the inner iteration at the second time level.

\subsection{Robustness and efficiency comparison}

We compare the proposed PDHG solver with ADMM and PSD on a $512 \times 512$ grid in $\Omega = [0, L]^2$, with $L = 3.2$.
For each parameter configuration, we apply all three solvers to the same two input fields for one time step.
The first input is the initial condition
\begin{equation}
    u^{(0)}(x, y) = 0.95 \sin\left(\frac{2\pi x}{L}\right) \cos\left(\frac{2\pi y}{L}\right).
    \notag
\end{equation}
The second input is the PDHG solution at $T = 0.1$ obtained with $\|u^{k+1} - u^k\|_\infty < 10^{-10}$. Using the same inputs isolates the cost of a single solve from differences accumulated along separate time trajectories.

We set $(\tau, \delta) = (0.045, 20)$ for PDHG.
For Algorithm~1 of \cite{li2025overcoming}, we take $\alpha = 0.5$, $\rho_u = \Delta t^{-1/2}$ and $\rho_w = \Delta t^{1/2}$.
We initialize $u_2^0 = u^{(n)}$, $w_2^0 = \mu^{(n)} - \theta_0 u^{(n)} - \epsilon^2 \Delta_h u^{(n)}$, $u_3^0 = \mu^{(n)} - \theta_0 u^{(n)} - (1 - \alpha)w_2^0$ and $w_3^0 = 0$.
For PSD, we use the preconditioner $B_h^{-1} + \Delta t I + \epsilon^2 \Delta t B_h$ and the one-dimensional minimization in Algorithm~1 of \cite{diegel2025convergence}.
A safeguarded Newton iteration finds the zero of the directional derivative to a tolerance of $10^{-10}$ relative to its initial magnitude or a bracket width below $10^{-14}$.

For an iterate $v$ with $\|v\|_\infty < 1$, we eliminate the dual variable by \eqref{eq:kkt_mu} and define the discrete residual corresponding to \eqref{eq:kkt_u} by
\begin{equation}
    R_h(v) = \frac{1}{\Delta t} B_h^{-1} P_0 (v - u^{(n)}) + \epsilon^2 B_h P_0 v
    + P_0 \big( 2 \mathrm{arctanh}(v) - \theta_0 u^{(n)} \big),
    \notag
\end{equation}
where $P_0$ denotes the projection onto the zero-mean subspace. The iteration is terminated at the first $v$ satisfying
\begin{equation}
    \|R_h(v)\|_\infty \leq 10^{-8}, \qquad |\mathrm{mean}(v - u^{(n)})| \leq 10^{-10}.
    \notag
\end{equation}
Here $v = u_2$ for ADMM.
For each input, we also compute a reference solution by the Newton--Krylov method, with a PCG tolerance of $10^{-10}$ and a nonlinear residual tolerance of $10^{-11}$.
The largest reference residual on this grid is $6.95 \times 10^{-12}$.

\begin{remark}[Energy dissipation]
    To distinguish the decay of $V_h^k$ in the inner iteration from energy dissipation over a first-order time step, we define the discrete free energy
    \begin{equation}
        E_h(z) = \frac{\epsilon^2}{2} \langle -\Delta_h z, z \rangle_\Omega + h^d \sum_{\boldsymbol{i}} \Psi_{\mathrm{FH}}(z_{\boldsymbol{i}}).
        \notag
    \end{equation}
    Suppose that $\|u^{(n)}\|_\infty \leq 1$, $\|v\|_\infty < 1$ and $q = v - u^{(n)}$ has zero mean.
    Taking the discrete inner product of $R_h(v)$ with $q$ removes the mean corrections.
    By convexity of the gradient energy and mixing entropy at $v$, together with concavity of $-\theta_0 z^2/2$ at $u^{(n)}$, we obtain
    \begin{equation}
        E_h(v) - E_h(u^{(n)}) + \frac{1}{\Delta t} \|q\|_{-1,h}^2 \leq \langle R_h(v), q \rangle_\Omega,
        \qquad \|q\|_{-1,h}^2 := \langle B_h^{-1} q, q \rangle_\Omega.
        \notag
    \end{equation}
    In particular, the exact solution dissipates energy. For an inexact solution of the same mass, the Cauchy--Schwarz inequality gives the sufficient condition
    \begin{equation}
        |\Omega|^{1/2} \|R_h(v)\|_\infty \|q\|_{2,h} \leq \frac{1}{\Delta t} \|q\|_{-1,h}^2.
        \notag
    \end{equation}
    This criterion applies to mass-preserving iterates. The residual tolerance by itself does not imply the criterion, and the mean tolerance permits a nonzero mass error.
\end{remark}

Each PDHG update requires one forward and one inverse FFT, while the coupled ADMM update requires two of each.
Both methods solve one scalar equation at each grid point with a Newton correction tolerance of $10^{-13}$. Excluding fixed data and temporary arrays, PDHG retains two fields and ADMM four, with $u_2$ stored through $2 \mathrm{arctanh}(u_2)$.
Each residual evaluation requires an additional FFT pair.
In PSD, the same residual is used to compute the search direction, which requires one FFT pair and is followed by a scalar line search.

\begin{figure}[!htbp]
    \centering
    \includegraphics[width=0.91\textwidth]{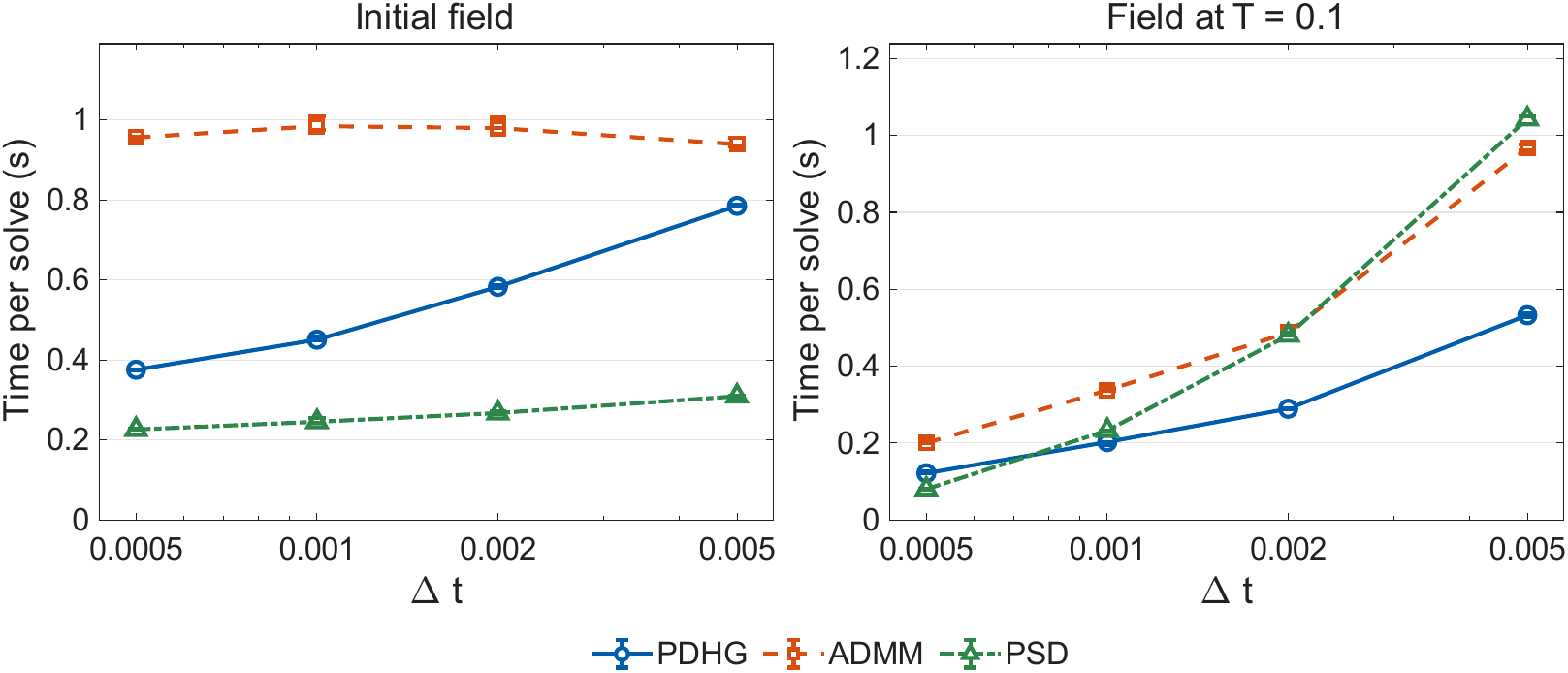}
    \caption{Elapsed time per solve for varying $\Delta t$, with $\epsilon = 0.2$ and $\theta_0 = 5$. The bars indicate the range over three runs.}
    \label{fig:vary_dt_3algs}
\end{figure}

\begin{figure}[!htbp]
    \centering
    \includegraphics[width=0.91\textwidth]{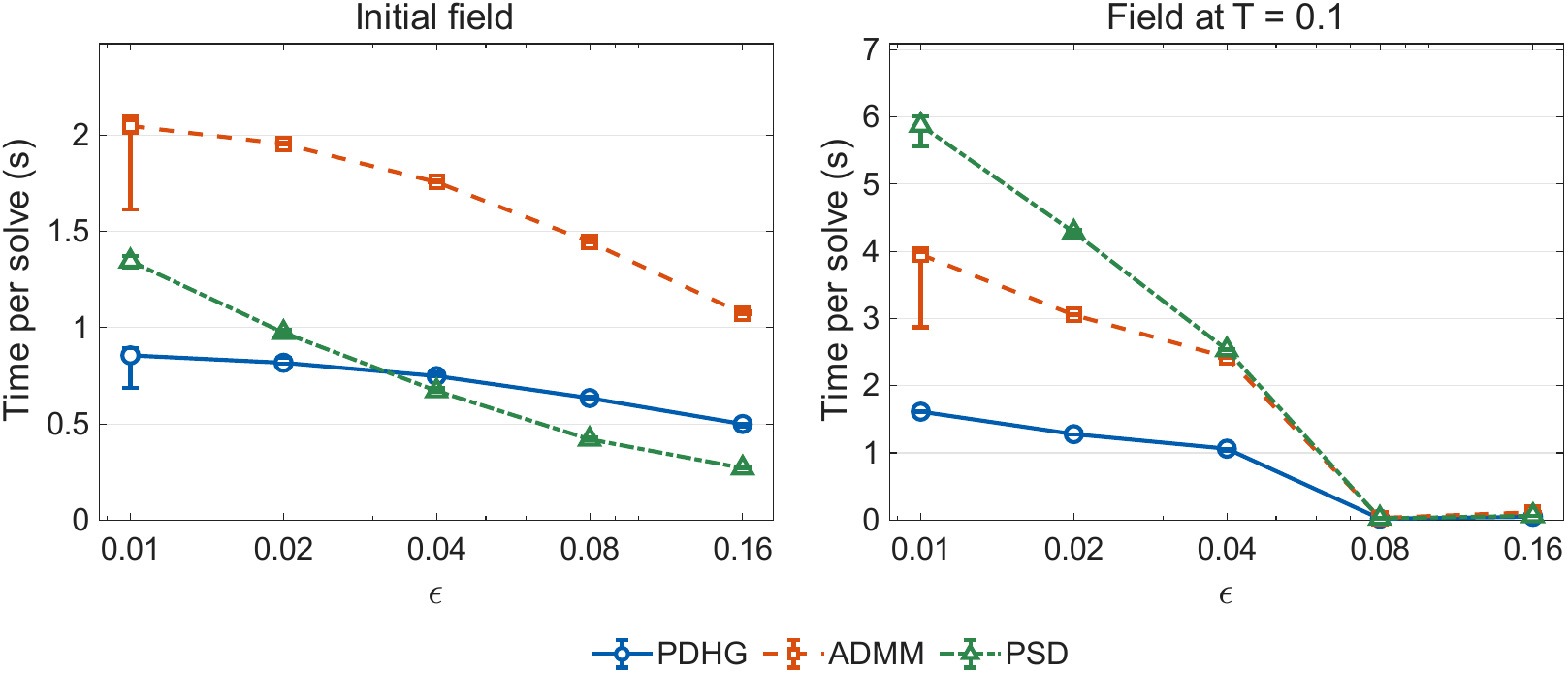}
    \caption{Elapsed time per solve for varying $\epsilon$, with $\Delta t = 0.001$ and $\theta_0 = 5$. The bars indicate the range over three runs.}
    \label{fig:vary_eps_3algs}
\end{figure}

For the fixed-input comparison, each solver is warmed up once at the start of a batch. Each input is then tested in three timed runs with the solver order rotated cyclically.
The elapsed time includes initialization, inner solves and stopping tests.
The Fourier multipliers, input and reference solutions are prepared before timing, and postprocessing is excluded. Figs.~\ref{fig:vary_dt_3algs} and~\ref{fig:vary_eps_3algs} report the median and range of the three timings.

Table~\ref{tab:matched} covers two inputs for each of nine parameter sets.
All accepted solutions satisfy $\|v\|_\infty < 0.987$.
The largest absolute mean change is below $3 \times 10^{-15}$, and the largest observed increase in free energy per unit area is below $3 \times 10^{-16}$.

\begin{table}[!htbp]
    \centering
    \caption{Mean iteration counts for the two inputs and maximum residuals and errors over all $18$ problems on the $512 \times 512$ grid.}
    \label{tab:matched}
    \small
    \begin{tabular}{@{}lcccc@{}}
        \toprule
        Solver & Initial field & $T=0.1$ & $\|R_h(v)\|_\infty$ & $\|v-u_{\mathrm{ref}}\|_\infty$ \\
        \midrule
        PDHG & 41.67 & 35.89 & $9.38 \times 10^{-9}$ & $2.22 \times 10^{-9}$ \\
        ADMM & 62.33 & 56.78 & $9.57 \times 10^{-9}$ & $2.25 \times 10^{-9}$ \\
        PSD  & 27.56 & 90.67 & $9.79 \times 10^{-9}$ & $8.20 \times 10^{-10}$ \\
        \bottomrule
    \end{tabular}
\end{table}

For $\Delta t = 0.001$ and $\theta_0 = 5$, the cost depends on the input field and the interfacial width.
On the initial field with $\epsilon = 0.2$, PSD takes $0.245$ s, PDHG $0.451$ s and ADMM $0.984$ s.
On the field at $T = 0.1$ with $\epsilon = 0.01$, PDHG takes $1.61$ s, ADMM $3.95$ s and PSD $5.88$ s.

We next examine the cost of time refinement.
On a $64 \times 64$ grid with $L = 3.2$, we advance each solver to $T = 0.025$ from the initial field above, taking $\epsilon = 0.2$ and $\theta_0 = 5$.
We use time steps $\Delta t = 0.005$ and $\Delta t/36$ with the same stopping tests.
The errors in Table~\ref{tab:timecost} are measured against the Newton--Krylov solution on the same grid with time step $\Delta t/144$.
The root mean square difference between this reference and the corresponding solution with time step $\Delta t/72$ is $1.37 \times 10^{-3}$.

\begin{table}[!htbp]
    \centering
    \caption{Total inner iterations, median elapsed time (s) over three runs and root mean square error at $T = 0.025$. The errors agree across the three solvers to the digits shown.}
    \label{tab:timecost}
    \small
    \begin{tabular}{@{}lrrrrrrc@{}}
        \toprule
        & \multicolumn{2}{c}{PDHG} & \multicolumn{2}{c}{ADMM} & \multicolumn{2}{c}{PSD} & \\
        \cmidrule(lr){2-3}\cmidrule(lr){4-5}\cmidrule(lr){6-7}
        Step size & Iter. & Time & Iter. & Time & Iter. & Time & Error \\
        \midrule
        $\Delta t$ & 266 & 0.134 & 221 & 0.145 & 84 & 0.049 & $1.10 \times 10^{-1}$ \\
        $\Delta t/36$ & 2562 & 1.117 & 7154 & 4.337 & 1190 & 0.610 & $4.05 \times 10^{-3}$ \\
        \bottomrule
    \end{tabular}
\end{table}

On this grid, time refinement reduces the error relative to the reference and increases the total cost for all three solvers. PSD is fastest at both step sizes.

To examine the solver behavior near the logarithmic singularities, we take $L = 1$, $N = 64$, $\epsilon = 0.01$ and $\Delta t = 0.005$.
Starting from $u^{(0)}(x, y) = 0.95 \sin(2\pi x) \cos(2\pi y)$, we solve the first-order scheme for one time step at $\theta_0 = 6, 8, 10, 12$.
We use the same solver parameters and stopping criteria, with an outer iteration limit of $10^5$ for all three solvers. After one warm-up per solver at $\theta_0 = 6$, each case is timed three times in cyclic order.
We measure the distance to the pure states by $1 - \|u_{\mathrm{ref}}\|_\infty$, where $u_{\mathrm{ref}}$ is the Newton--Krylov solution for each $\theta_0$.

\begin{table}[!htbp]
    \centering
    \setlength{\tabcolsep}{4pt}
    \caption{Iteration counts, median elapsed times (s) and attained residuals near the logarithmic singularities. In each group the columns correspond to PDHG (P), ADMM (A) and PSD (S).}
    \label{tab:near_bound}
    \small
    \begin{tabular}{@{}ccrrrrrrrrr@{}}
        \toprule
        $\theta_0$ & $1-\|u_{\mathrm{ref}}\|_\infty$ & \multicolumn{3}{c}{Iterations} & \multicolumn{3}{c}{Time (s)} & \multicolumn{3}{c}{$10^9\|R_h(v)\|_\infty$} \\
        \cmidrule(lr){3-5}\cmidrule(lr){6-8}\cmidrule(lr){9-11}
        & & P & A & S & P & A & S & P & A & S \\
        \midrule
        6  & $1.44 \times 10^{-2}$ & 162 & 131 & 185   & 0.074 & 0.082 & 0.154  & 9.68 & 9.53 & 9.52 \\
        8  & $2.65 \times 10^{-3}$ & 166 & 134 & 974   & 0.075 & 0.084 & 0.829  & 9.69 & 9.84 & 9.73 \\
        10 & $4.43 \times 10^{-4}$ & 168 & 136 & 5707  & 0.070 & 0.083 & 4.747  & 9.25 & 9.00 & 9.99 \\
        12 & $7.07 \times 10^{-5}$ & 168 & 136 & 32444 & 0.076 & 0.090 & 26.589 & 9.11 & 8.91 & 9.99 \\
        \bottomrule
    \end{tabular}
\end{table}

As shown in Table~\ref{tab:near_bound}, increasing $\theta_0$ from $6$ to $12$ decreases the distance to the pure states by a factor of about $200$.
The iteration counts range from $162$ to $168$ for PDHG and from $131$ to $136$ for ADMM.
With the preconditioner used here, the PSD count increases from $185$ to $32444$.
All three solvers meet both stopping criteria and satisfy $\|v - u_{\mathrm{ref}}\|_\infty < 4.2 \times 10^{-9}$.

\appendix
\section{Proof of Proposition~\ref{thm:separation}}

\begin{proof}
Define
$$
F(u)=(1+u)\ln(1+u) + (1-u)\ln(1-u),\quad u\in [-1,1].
$$
For $\lambda \in (0, 1)$, we adopt the following standard approximation of $F$ (see, e.g., \cite{MT2016, GGW2018}):
\begin{align}
F_{\lambda}(r)=
\begin{cases}
 \displaystyle{\sum_{j=0}^2 \frac{1}{j!}}
 F^{(j)}(1-\lambda) \left[r-(1-\lambda)\right]^j,
 \qquad\qquad \   \forall\,r\geq 1-\lambda,\\
 F(r), \qquad \qquad \qquad \qquad \qquad \qquad \qquad \qquad
 \forall\, r\in[-1+\lambda, 1-\lambda],\\
 \displaystyle{\sum_{j=0}^2
 \frac{1}{j!}} F^{(j)}(-1+\lambda)\left[ r-(-1+\lambda)\right]^j,
 \qquad\ \ \ \forall\, r\leq -1+\lambda.
 \end{cases}
 \notag
\end{align}
It follows that $F_\lambda\in C^{2}(\mathbb{R})$, $F_\lambda(0)=0$ and
$F_\lambda''(r)\ge 2$ for all $r\in \mathbb{R}$.
Moreover, we have
$$
F_\lambda(r)\leq F(r),\quad \forall\, r\in [-1,1] \quad \text{and}\quad
|F_\lambda'(r)|\leq |F'(r)|,\quad \forall\, r\in (-1,1).
$$
With the aid of $F_\lambda$, we define the regularized energy functional $\mathcal{J}_\lambda : \mathcal{A}_1 \to \mathbb{R}$, that is,
\begin{equation} \notag
    \mathcal{J}_\lambda(u) = \frac{1}{2\Delta t} \|u - u^{(n)}\|_{-1}^2 + \frac{\epsilon^2}{2} \|\nabla u\|^2 + \int_\Omega F_{\lambda}(u) \, \mathrm{d}x - \int_\Omega \theta_0 u^{(n)} u \, \mathrm{d}x,
\end{equation}
where $\mathcal{A}_1 = \{ u \in H^1_{\mathrm{per}}(\Omega) \mid \mathrm{mean}(u) = \mathrm{mean}(u^{(n)}) \}$. By the construction of $F_\lambda$, the assumption $\|u^{(n)}\|_{\infty}\leq 1$ and Young's inequality, it holds
$$
 \int_\Omega F_{\lambda}(u) \, \mathrm{d}x - \int_\Omega \theta_0 u^{(n)} u \, \mathrm{d}x \geq -L,
 \quad \forall\, u\in H^1_{\mathrm{per}}(\Omega),
$$
where $L\geq 0$ may depend on $\theta_0$, $\Omega$, but is independent of $\lambda$ and $u$.

We can check that $\mathcal{J}_\lambda$ is strictly convex, coercive, and weakly lower semicontinuous on $\mathcal{A}_1$. Consequently, it admits a unique minimizer $u_\lambda \in \mathcal{A}_1$, which is
the weak solution to the associated Euler--Lagrange equation. Namely, we have
\begin{align}
\int_\Omega  \Big(\epsilon^2 \nabla u_\lambda\cdot \nabla v  + F'_{\lambda}(u_\lambda) v - \theta_0 u^{(n)} v
+ \frac{1}{\Delta t} \nabla (-\Delta)^{-1}(u_\lambda-u^{(n)})\cdot \nabla  (-\Delta)^{-1} v\Big)\,\mathrm{d}x =0,
\label{eq:reg}
\end{align}
for any $v\in \mathring{H}^1_{\mathrm{per}}(\Omega)$.
Since $F'_{\lambda}(u_\lambda) \in L^2_{\mathrm{per}}(\Omega)$ due to the linear growth of $F_\lambda'$, the standard elliptic regularity theory implies that
$u_\lambda \in H^2_{\mathrm{per}}(\Omega)$.
Define
\begin{align}
w_\lambda =-\frac{1}{\Delta t} (-\Delta)^{-1}(u_\lambda - u^{(n)}) +  \frac{1}{|\Omega|} \int_\Omega \big(F'_{\lambda}(u_\lambda) - \theta_0 u^{(n)}\big)\,\mathrm{d}x.
\label{eq:reg_1}
\end{align}
We have $w_\lambda\in H^2_{\mathrm{per}}(\Omega)$ and
\begin{equation} \label{eq:reg_2}
    - \epsilon^2 \Delta u_\lambda + F'_{\lambda}(u_\lambda) - \theta_0 u^{(n)}  =  w_\lambda,\quad \text{a.e. in}\ \Omega.
\end{equation}

Applying $\Delta$ to \eqref{eq:reg_1} gives $u_\lambda - u^{(n)} = \Delta t \Delta w_\lambda$. Testing this relation with $w_\lambda$ and \eqref{eq:reg_2} with $u_\lambda - u^{(n)}$ yields
\begin{align}
    \int_\Omega (u_\lambda - u^{(n)}) w_\lambda \, \mathrm{d}x &= -\Delta t \|\nabla w_\lambda\|^2, \label{eq:test_1}
\end{align}
and
\begin{align}
    &\epsilon^2 \int_\Omega \nabla u_\lambda \cdot \nabla (u_\lambda - u^{(n)}) \, \mathrm{d}x + \int_\Omega F'_\lambda(u_\lambda)(u_\lambda - u^{(n)}) \, \mathrm{d}x
    \notag \\
    &\qquad = \int_\Omega w_\lambda (u_\lambda - u^{(n)}) \, \mathrm{d}x + \int_\Omega \theta_0 u^{(n)} (u_\lambda - u^{(n)}) \, \mathrm{d}x. \label{eq:test_2}
\end{align}
Substituting \eqref{eq:test_1} into \eqref{eq:test_2} yields
\begin{equation} \label{eq:test_sub}
    \epsilon^2 \int_\Omega \nabla u_\lambda \cdot \nabla (u_\lambda - u^{(n)}) \, \mathrm{d}x + \int_\Omega F'_\lambda(u_\lambda)(u_\lambda - u^{(n)}) \, \mathrm{d}x + \Delta t \|\nabla w_\lambda\|^2 = \int_\Omega \theta_0 u^{(n)} (u_\lambda - u^{(n)}) \, \mathrm{d}x.
\end{equation}
It easily follows that
\begin{align}
\epsilon^2 \int_\Omega \nabla u_\lambda \cdot \nabla (u_\lambda - u^{(n)}) \, \mathrm{d}x &\geq \frac{\epsilon^2}{2} \|\nabla u_\lambda\|_{L^2(\Omega)}^2 - \frac{\epsilon^2}{2} \|\nabla u^{(n)}\|_{L^2(\Omega)}^2, \label{eq:convex_grad}
\end{align}
By the convexity of $F_\lambda$, we have
\begin{align}
    \int_\Omega F'_\lambda(u_\lambda)(u_\lambda - u^{(n)})\,\mathrm{d}x &\geq \int_\Omega \big(F_\lambda(u_\lambda) - F_\lambda(u^{(n)})\big)\,\mathrm{d}x. \label{eq:convex_F}
\end{align}
In view of \eqref{eq:convex_grad}, \eqref{eq:convex_F}, we infer from \eqref{eq:test_sub} that
\begin{align}
    & \frac{\epsilon^2}{2} \|\nabla u_\lambda\|^2 + \int_\Omega F_\lambda(u_\lambda) \, \mathrm{d}x + \Delta t \|\nabla w_\lambda\|^2 \notag \\
    &\qquad \le \frac{\epsilon^2}{2} \|\nabla u^{(n)}\|^2 + \int_\Omega F_\lambda(u^{(n)}) \, \mathrm{d}x + \int_\Omega \theta_0 u^{(n)} (u_\lambda - u^{(n)}) \, \mathrm{d}x.
    \label{eq:energy_ineq}
\end{align}
Using Young's inequality and the Poincar\'{e}--Wirtinger inequality, we can control the last term on the right-hand side of \eqref{eq:energy_ineq} as follows
\begin{equation} \notag
    \int_\Omega \theta_0 u^{(n)} (u_\lambda - u^{(n)}) \, \mathrm{d}x  \le  \frac{\epsilon^2}{4} \|\nabla u_\lambda\|^2 + C(\epsilon, u^{(n)}) .
\end{equation}
Recalling that $F_\lambda(s) \le F(s)$ for $s\in [-1,1]$ and $\|u^{(n)}\|_\infty\leq 1$, we can deduce that
\begin{equation} \label{eq:u_H1_bound}
    \frac{\epsilon^2}{4} \|\nabla u_\lambda\|^2 + \int_\Omega F_\lambda(u_\lambda) \, \mathrm{d}x + \Delta t \|\nabla w_\lambda\|^2 \le \frac{\epsilon^2}{2} \|\nabla u^{(n)}\|^2 + \int_\Omega F(u^{(n)}) \, \mathrm{d}x+ C(\epsilon, u^{(n)}),
\end{equation}
where the right-hand side is independent of the approximating parameter $\lambda$.
Since $F_\lambda\geq 0$, we infer from \eqref{eq:u_H1_bound} that
$$
\|\nabla u_\lambda\| \le C,\quad \|\nabla w_\lambda \|\leq \frac{C}{\sqrt{\Delta t}},
$$
for some $C>0$ that is uniform in $\lambda$.

Using the mass conservation property $\mathrm{mean}(u_\lambda) = \mathrm{mean}(u^{(n)})$ and the Poincar\'{e}--Wirtinger inequality, we easily obtain the uniform estimate $\|u_\lambda\|_{H^1(\Omega)} \le C$. Next, testing \eqref{eq:reg_2} with $u_\lambda - \mathrm{mean}(u_\lambda)$ yields
\begin{align}
   & \epsilon^2 \|\nabla u_\lambda\|^2 + \int_\Omega F'_\lambda(u_\lambda)(u_\lambda - \mathrm{mean}(u_\lambda)) \, \mathrm{d}x \notag \\
    &\qquad  = \int_\Omega \big(w_\lambda + \theta_0 u^{(n)}\big)(u_\lambda - \mathrm{mean}(u_\lambda)) \, \mathrm{d}x\notag \\
    &\qquad \leq \|w_\lambda - \mathrm{mean}(w_\lambda)\|
    \|u_\lambda - \mathrm{mean}(u_\lambda)\|
    + |\theta_0|\|u^{(n)}\|\|u_\lambda - \mathrm{mean}(u_\lambda)\|
    \notag \\
    &\qquad \leq C\|\nabla w_\lambda\|\|\nabla u_\lambda\|+ C\|u^{(n)}\|\|\nabla u_\lambda\|,
    \label{eq:mz_test}
\end{align}
where the right-hand side is bounded independently of $\lambda$ for fixed $\Delta t$.
Recall the following inequality for the regularized potential (see, e.g., \cite{miranville2004robust})
$$
\|F'_\lambda(u_\lambda)\|_{L^1(\Omega)} \leq \alpha \int_\Omega F'_\lambda(u_\lambda)(u_\lambda - \mathrm{mean}(u_\lambda)) \, \mathrm{d}x + \beta,
$$
where $\alpha, \beta > 0$ may depend on $\mathrm{mean}(u^{(n)}) \in (-1, 1)$, $F$ and $\Omega$, but are independent of $\lambda$. We infer from \eqref{eq:mz_test} that
\begin{equation} \label{eq:F_prime_L1}
    \|F'_\lambda(u_\lambda)\|_{L^1(\Omega)}  \le C.
\end{equation}
The estimate \eqref{eq:F_prime_L1} combined with \eqref{eq:reg_1} implies $|\mathrm{mean}(w_\lambda)| \le C$. Using the Poincar\'{e}--Wirtinger inequality and the estimate on $\nabla w_\lambda$, we obtain the uniform bound $\|w_\lambda\|_{H^1(\Omega)} \le C$. Here, $C>0$ is independent of $\lambda$ but depends on $\Delta t$.

Testing \eqref{eq:reg_2} with $F'_\lambda(u_\lambda)$, we obtain
\begin{equation} \label{eq:F_prime_L2_test}
    \int_\Omega w_\lambda F'_\lambda(u_\lambda) \, \mathrm{d}x = -\epsilon^2 \int_\Omega \Delta u_\lambda F'_\lambda(u_\lambda) \, \mathrm{d}x + \|F'_\lambda(u_\lambda)\|^2 - \theta_0 \int_\Omega u^{(n)} F'_\lambda(u_\lambda) \, \mathrm{d}x.
\end{equation}
Since $\int_\Omega -\Delta u_\lambda F'_\lambda(u_\lambda) \, \mathrm{d}x = \int_\Omega F''_\lambda(u_\lambda) |\nabla u_\lambda|^2 \, \mathrm{d}x \ge 0$, rearranging \eqref{eq:F_prime_L2_test} gives
\begin{equation} \notag
    \|F'_\lambda(u_\lambda)\|^2 \le \int_\Omega (w_\lambda + \theta_0 u^{(n)}) F'_\lambda(u_\lambda) \, \mathrm{d}x.
\end{equation}
Applying the Cauchy--Schwarz inequality and the aforementioned estimate on $w_\lambda$, we get
\begin{equation} \notag
    \|F'_\lambda(u_\lambda)\| \le C.
\end{equation}

The $H^1$ bounds give a subsequence along which $u_\lambda$ and $w_\lambda$ converge strongly in $L^2$ and almost everywhere. On the set where $|u| \geq 1$, monotonicity of $F'_\lambda$ implies $|F'_\lambda(u_\lambda)| \to \infty$: for each $s \in (0,1)$, eventually $|u_\lambda| \geq s$ and $|F'_\lambda(u_\lambda)| \geq F'(s)$. Fatou's lemma and the uniform $L^2$ bound therefore give $|u| < 1$ almost everywhere. At these points, $F'_\lambda(u_\lambda)$ converges to $F'(u)$. Together with the $L^2$ bound, this identifies the weak limit. In summary, along the subsequence,
\begin{align*}
    u_\lambda &\to u \quad \text{weakly in } H_\mathrm{per}^1(\Omega),\ \text{strongly in } L_\mathrm{per}^2(\Omega) \text{ and a.e. in } \Omega,  \\
    w_\lambda &\to w \quad \text{weakly in } H_\mathrm{per}^1(\Omega),\ \ \text{strongly in } L_\mathrm{per}^2(\Omega) \text{ and a.e. in } \Omega,  \\
    F'_\lambda(u_\lambda) &\to F'(u) \quad \text{weakly in } L_\mathrm{per}^2(\Omega) \text{ and a.e. in } \Omega.
\end{align*}

Passing to the limit in \eqref{eq:reg_1}, we obtain $\mathrm{mean}(w) = \mathrm{mean}(F'(u) - \theta_0 u^{(n)})$ and
\begin{align}
\frac{1}{\Delta t} \int_\Omega (u - u^{(n)}) v\,\mathrm{d}x= - \int_\Omega \nabla w \cdot \nabla v\,\mathrm{d}x,\quad \forall\, v\in H^1_{\mathrm{per}}(\Omega),
\label{eq:lim-w}
\end{align}
as well as
\begin{align}
\frac{1}{\Delta t} \int_\Omega \nabla (-\Delta)^{-1}(u - u^{(n)}) \cdot \nabla (-\Delta)^{-1} v\,\mathrm{d}x=  -\int_\Omega  w v\,\mathrm{d}x,\quad \forall\, v\in \mathring{H}^1_{\mathrm{per}}(\Omega).
\label{eq:lim-ww}
\end{align}
Passing to the limit in \eqref{eq:reg} and using \eqref{eq:lim-ww}, we obtain the following identity for zero-mean test functions. By the above expression for $\mathrm{mean}(w)$, it also holds for constant test functions. Hence,
\begin{align}
\int_\Omega  \Big(\epsilon^2 \nabla u \cdot \nabla v  + F'(u) v - \theta_0 u^{(n)} v
- wv\Big)\,\mathrm{d}x = 0,\quad \forall\, v\in H^1_{\mathrm{per}}(\Omega).
\label{eq:lim-u}
\end{align}
By \eqref{eq:lim-w} and periodic elliptic regularity, $w \in H^2_{\mathrm{per}}(\Omega)$.
Since $F'(u) \in L^2_{\mathrm{per}}(\Omega)$, \eqref{eq:lim-u} yields $u \in H^2_{\mathrm{per}}(\Omega)$.
Setting $u^{(n+1)} = u$ and $w^{(n+1)} = w$, we obtain
\begin{align}
    \frac{u^{(n+1)} - u^{(n)}}{\Delta t} &= \Delta w^{(n+1)} \quad \text{a.e. in }  \Omega , \label{eq:limit_eq_1} \\
    -\epsilon^2 \Delta u^{(n+1)} + F'(u^{(n+1)}) &= w^{(n+1)} + \theta_0 u^{(n)} \quad \text{a.e. in }  \Omega.
    \label{eq:limit_eq_2}
\end{align}

Set $g = w^{(n+1)} + \theta_0 u^{(n)}$, which is bounded by the embedding $H^2_{\mathrm{per}}(\Omega) \hookrightarrow L^\infty(\Omega)$ for $d \leq 3$. With $s = \tanh(\|g\|_\infty/2)$, test \eqref{eq:limit_eq_2} with $(u^{(n+1)} - s)_+$. Wherever the test function is positive, $F'(u^{(n+1)}) > F'(s) = \|g\|_\infty$. The gradient and reaction terms in the resulting equation are nonnegative, so the test function vanishes. Applying the same argument to $-u^{(n+1)}$ gives the lower bound $u^{(n+1)} \geq -s$ (cf. \cite[Lemma A.1]{CG2020}). Thus
\begin{equation}
\notag
   \|F'(u^{(n+1)})\|_{\infty}\leq  \|w^{(n+1)} + \theta_0 u^{(n)}\|_{\infty}.
\end{equation}
Taking $\delta_1 = (1-s)/2$ gives the strict separation bound
$$
    \|u^{(n+1)}\|_{\infty} \le 1-\delta_1 < 1.
$$

Finally, we address the uniqueness. Let $(u_1^{(n+1)}, w_1^{(n+1)})$ and $(u_2^{(n+1)}, w_2^{(n+1)})$ be two solutions in $H^2_{\mathrm{per}}(\Omega) \times H^2_{\mathrm{per}}(\Omega)$ satisfying \eqref{eq:limit_eq_1}--\eqref{eq:limit_eq_2}. We define their differences as $U := u_1^{(n+1)} - u_2^{(n+1)}$ and $W := w_1^{(n+1)} - w_2^{(n+1)}$, which satisfy
\begin{align}
    \frac{U}{\Delta t} &= \Delta W \quad \text{a.e. in } \Omega, \label{eq:uniq_1} \\
    -\epsilon^2 \Delta U + F'(u_1^{(n+1)}) - F'(u_2^{(n+1)}) &= W \quad \text{a.e. in } \Omega. \label{eq:uniq_2}
\end{align}

Testing \eqref{eq:uniq_2} with $U$ and integrating over $\Omega$, we obtain
\begin{equation} \label{eq:uniq_test}
    \epsilon^2 \int_\Omega |\nabla U|^2 \, \mathrm{d}x + \int_\Omega \left( F'(u_1^{(n+1)}) - F'(u_2^{(n+1)}) \right) U \, \mathrm{d}x = \int_\Omega W U \, \mathrm{d}x.
\end{equation}
Substituting $U = \Delta t \Delta W$ from \eqref{eq:uniq_1} into the right-hand side of \eqref{eq:uniq_test} and applying integration by parts, we have
\begin{equation} \label{eq:uniq_rhs}
    \int_\Omega W (\Delta t \Delta W) \, \mathrm{d}x = - \Delta t \int_\Omega |\nabla W|^2 \, \mathrm{d}x.
\end{equation}
Combining \eqref{eq:uniq_test} and \eqref{eq:uniq_rhs} gives
\begin{equation} \label{eq:uniq_final}
    \epsilon^2 \|\nabla U\|^2 + \int_\Omega \left( F'(u_1^{(n+1)}) - F'(u_2^{(n+1)}) \right) (u_1^{(n+1)} - u_2^{(n+1)}) \, \mathrm{d}x + \Delta t \|\nabla W\|^2 = 0.
\end{equation}

By monotonicity of $F'$, all terms in \eqref{eq:uniq_final} are nonnegative. In particular, $\nabla U=0$. Integrating \eqref{eq:uniq_1} gives $\mathrm{mean}(U)=0$, so $U=0$. Equation \eqref{eq:uniq_2} then gives $W=0$.

\end{proof}

\section*{Acknowledgments}

\noindent\textbf{Funding.} W.~Chen was partially supported by the National Natural Science Foundation of China (Grant Nos.~12471369 and 12241101). H.~Wu was partially supported by the Natural Science Foundation of Shanghai (Grant No.~25ZR1401023). W.~Chen and H.~Wu are members of the Key Laboratory of Mathematics for Nonlinear Sciences (Fudan University), Ministry of Education of China.

\section*{Declarations}

\noindent\textbf{Competing interests.} The authors declare no competing interests.

\medskip
\noindent\textbf{Data availability.} Data sharing not applicable to this article as no datasets were generated or analyzed during the current study.

\medskip
\noindent\textbf{Declaration of generative AI use in the writing process.}
The authors used OpenAI Codex to assist with writing the manuscript and checking the mathematical proofs.

\end{document}